\documentclass[11pt]{article}

\usepackage[margin=1in]{geometry}
\usepackage[T1]{fontenc}
\usepackage{amsmath,amssymb,amsthm,mathtools}
\usepackage{booktabs,graphicx,placeins}
\graphicspath{{fig/}}
\usepackage[hidelinks,pdfusetitle]{hyperref}

\theoremstyle{plain}
\newtheorem{theorem}{Theorem}[section]
\newtheorem{lemma}[theorem]{Lemma}
\newtheorem{proposition}[theorem]{Proposition}
\newtheorem{corollary}[theorem]{Corollary}
\theoremstyle{definition}
\newtheorem{assumption}[theorem]{Assumption}
\newtheorem{example}{Example}[section]
\newtheorem{remark}{Remark}[section]

\newcommand{\R}{\mathbb{R}}
\newcommand{\bn}{\mathbf{n}}
\newcommand{\uin}{u_{\mathrm{in}}}
\newcommand{\Th}{\mathcal T_h}
\newcommand{\Eh}{\mathcal E_h}
\newcommand{\bx}{\mathbf X}
\newcommand{\gw}{\nabla_w}
\newcommand{\ip}[2]{\langle #1,#2\rangle}
\newcommand{\nr}[1]{\lVert #1\rVert}
\newcommand{\en}[1]{\nr{#1}_{1,h}}
\newcommand{\res}{\mathcal R_h}
\newcommand{\Ph}{\mathbf{Q}_{k-1}}
\newcommand{\dd}{\,\mathrm d}
\newcommand{\poly}{\mathbb P}
\newcommand{\bq}{\mathbf q}

\title{Instability under time refinement in weak Galerkin
methods for diffusion with explicit Robin fluxes on curved domains}
\author{Qingguang Guan\thanks{Email:
\href{mailto:qingguang.guan@usm.edu}{\texttt{qingguang.guan@usm.edu}}.
This work was partially supported by the National Science Foundation
under Grant No.~2447675.}\\[0.4em]
\small\textit{School of Mathematics and Natural Sciences, University of Southern Mississippi}\\
\small\textit{Hattiesburg, MS 39406, USA}}
\hypersetup{pdfauthor={Qingguang Guan}}
\date{ }

\begin{document}
\maketitle

\begin{abstract}
We study weak Galerkin (WG) methods for diffusion with a nonlinear
Robin flux. Diffusion is treated by backward Euler and the flux is
evaluated at the previous time step, so each step needs one linear solve.
We show that this scheme can be unstable at every step size because the
WG edge unknowns have no time derivative. For linear elements and the
flux $g(s)=-Ls$, $L>0$, the smallest amplification eigenvalue lies below
$-L/\tau_\Gamma$ and tends to it as $\Delta t\to0$, where $\tau_\Gamma$
is the minimum boundary stabilization weight. For $\tau_\Gamma<L$,
the amplitude of the corresponding alternating error pattern grows
without bound over a fixed time interval as $\Delta t\to0$. We
identify the sharp energy stability threshold on a fixed mesh for any
polynomial degree $k$.

On meshes with comparable neighboring cell diameters, raising only the
boundary weights to at least $2L$ gives a finite-time energy bound
uniform in $h$ and $\Delta t$, without a time-step restriction. This
holds for globally $L$-Lipschitz fluxes on polygonal and curved domains.
For smooth solutions the time-integrated energy
error is $O(h^k+\Delta t)$. Under homogeneous elliptic regularity the bulk and
time-integrated boundary $L^2$ errors are $O(h^{k+1/2}+\Delta t)$.
Stronger assumptions
on the flux and the domain improve the bulk error to
$O(h^{k+1}+\Delta t)$.
Numerical experiments on the unit disk confirm the predicted instability
and the effectiveness of the modified boundary weights, and support
the convergence estimates.
\end{abstract}



\section{Introduction}\label{sec:intro}

We study diffusion in a bounded planar domain $\Omega$ when the flux
through the boundary $\Gamma$ depends on the unknown boundary value,
\begin{equation}\label{eq:strong}
\left\{
\begin{aligned}
\frac{\partial u}{\partial t} - D\Delta u
  &= f(x,t) && \text{in } \Omega \times (0,T), \\
D\partial_n u
  &= g(x,t,\gamma u) && \text{on } \Gamma \times (0,T), \\
u(x,0) &= \uin(x) && \text{in } \Omega.
\end{aligned}
\right.
\end{equation}
Here $D>0$ is a constant diffusivity, $0<T<\infty$, $f$ is the source
and $\uin$ the initial state. We write $\gamma u$ for the trace of $u$
on $\Gamma$ and $\partial_n u=\nabla u\cdot\bn$ for the normal
derivative with outward unit normal $\bn$. The outward diffusive flux
is $-g(x,t,\gamma u)$, so positive $g$ represents inward exchange.
Diffusion problems with boundary exchange arise in solute transport
across capillary walls~\cite{Yousofvand2025}, calcium transport
across cell membranes~\cite{Bell2019,GuanQueisser2022,GurungGuan2025},
heat loss by radiation or evaporation~\cite{Jaeger1950}, chemical
reactions on the surfaces of solid
grains~\cite{ConcaDiazLinanTimofte2004}, and lithium exchange at the
surfaces of electrode particles in
batteries~\cite{DoyleFullerNewman1993,XuCao2026}.
Douglas and Dupont~\cite{DouglasDupont1973} studied Galerkin methods
for parabolic equations with nonlinear boundary conditions.

We use backward Euler for diffusion and evaluate the Robin flux using
the boundary value from the previous time step. Even for a nonlinear
flux, each step then requires just one linear solve with the same matrix.

Consider the flux $g(s)=-Ls$ with $L>0$. A higher boundary value
increases the outward flux, which tends to bring the value back down.
Suppose the computed boundary value is slightly too high. Using it
to set the flux for the next step can drive the new value too low.
The result can be an oscillation between overestimates and underestimates.

In a conforming finite element method, the solution inside a cell
determines its value on the boundary. Large time steps can amplify
the oscillation. Sufficiently small steps damp it, and the step size
need not decrease as the mesh is refined.
A similar time-step bound is known for an implicit--explicit scheme for
two coupled heat equations~\cite{ConnorsHowellLayton2009}. In our earlier
work~\cite[Thm.~6.1]{GuanQueisser2022}, we used conforming elements for a calcium
model with nonlinear Robin-type fluxes on the membranes. We also
treated diffusion implicitly and the fluxes explicitly, and proved
convergence for sufficiently small time steps, with a bound independent
of the mesh size.

Weak Galerkin (WG) methods compute separate values inside each cell
and on its edges. A stabilization weight controls how closely these
values agree. Only the cell equation contains a time derivative, so
a shorter step need not reduce the influence of the previous boundary
error. With linear WG elements, if the boundary weight is too small,
the oscillation can grow at every step, no matter how short the step.
Reducing the step size then repeats this amplification more often
over the same time interval. This instability is surprising in
comparison with the conforming method in~\cite{GuanQueisser2022}. There
a sufficiently small time step guarantees convergence, whereas here
reducing the time step can increase the error.
We observed this effect on the unit disk with a smooth nonlinear flux
and exact initial values (Table~\ref{tab:disk-projected}). With standard
weights, increasing the number of steps from 10 to 640 raised the
boundary error from $3.07\times10^{-8}$ to $0.204$. Raising
only the boundary weights reduced the error at 640 steps to
$3.70\times10^{-10}$.

WG methods were introduced by Wang and Ye~\cite{WangYe2013} and applied
to parabolic equations by Li and Wang~\cite{LiWang2013}. Other WG studies
address small edges~\cite{Guan2020SmallEdges}, variational
inequalities~\cite{GuanGunzburgerZhao2018} and nonlinear evolution
equations~\cite{GuanZhao2026AllenCahn,ZhaoGuan2023CahnHilliard}.
Cells with curved edges have been treated by virtual
elements~\cite{BeiraoRussoVacca2019}, hybrid high-order
methods~\cite{Yemm2024} and WG
elements~\cite{Mu2021,GuanQueisserZhao2023Curved,LiWangZhang2024}.
We use the spaces we developed
in~\cite{GuanQueisserZhao2023Curved}, whose edge functions are traces
of polynomials in the physical coordinates. That paper considered
prescribed boundary data, whereas here the flux depends on the unknown
edge value.

Related instability under time refinement has been observed for
semi-explicit elliptic--parabolic coupling: Altmann, Maier and
Unger~\cite[Sec.~5.3]{AltmannMaierUnger2021} give a finite-dimensional
example in which sufficiently strong coupling makes the scheme fail at
every tested step size. F\"orster, Wall and
Ramm~\cite{ForsterWallRamm2007} showed that, for a fixed spatial
discretization of incompressible fluid--structure interaction, every
sequentially staggered scheme becomes unstable at some ratio of the
fluid and structural densities. In our problem we can control
the instability by adjusting the boundary weights while keeping the
physical flux law unchanged. Our main results are the following.
\begin{itemize}
\setlength{\itemsep}{3pt}\setlength{\parsep}{0pt}\setlength{\parskip}{0pt}
\item \emph{Instability at every step size.} Let $\tau_\Gamma$ be the
  minimum boundary weight defined in~\eqref{eq:tau-gamma}, and take
  linear elements and $g(s)=-Ls$. If
  $\tau_\Gamma<L$, a spatial error pattern reverses sign at every time
  step and grows in amplitude by more than the factor
  $(L/\tau_\Gamma)^{T/\Delta t}$ up to time $T$, so the growth becomes
  unbounded as $\Delta t\to0$ (Theorem~\ref{thm:imex-mode}). With the
  standard weights $h_K^{-1}$ this happens if a boundary cell has
  diameter above $1/L$.
\item \emph{Sharp threshold.} On a fixed mesh with $\tau_\Gamma>L$,
  perturbations satisfy an energy bound uniform in the number of steps
  for every flux with Lipschitz constant at most $L$. If
  $\tau_\Gamma\le L$, this bound already fails for $g(s)=-Ls$, both for
  linear elements and for every degree on polygonal domains. At the
  threshold $\tau_\Gamma=L$ in these cases, modal amplitudes can remain
  bounded over a fixed time interval, while the accumulated energy
  estimate relative to the initial data fails to be uniform in the
  number of steps. In
  general the exact condition is $\mu_h>L$, where $\mu_h\ge\tau_\Gamma$ is
  defined in~\eqref{eq:edge-threshold}
  (Section~\ref{sec:instability} and Corollary~\ref{cor:imex-threshold}).
\item \emph{Larger boundary weights.} On meshes with comparable
  neighboring cell diameters, it suffices to raise only the boundary
  weights to at least $2L$. For globally $L$-Lipschitz fluxes the energy
  bound over a finite time interval is then uniform in the mesh size $h$
  and $\Delta t$, with no time-step restriction
  (Proposition~\ref{prop:local-weight} and
  Theorem~\ref{thm:imex-stability}). Individual steps may still amplify
  a perturbation. For $g(s)=-Ls$ every mode decays once $\Delta t$ is
  below an $h$-independent bound.
\item \emph{Error estimates.} With larger boundary weights and smooth solutions,
  the energy error is $O(h^k+\Delta t)$ for elements of degree $k$. On
  convex domains and domains with $C^{1,1}$ boundary, the bulk and
  time-integrated boundary $L^2$ errors are $O(h^{k+1/2}+\Delta t)$
  (Theorem~\ref{thm:imex-error}). The bulk error improves to
  $O(h^{k+1}+\Delta t)$ if, for example, the boundary is $C^{1,1}$ and
  $\partial_s g(x,t,s)$ is Lipschitz continuous in $x$ and $s$,
  uniformly in $t$ (Theorem~\ref{thm:optimal}).
\end{itemize}

The constant $L$ follows directly from the flux law, so the weight $2L$
is explicit. Two examples are the Hill uptake
law~\cite{KeenerSneyd2009,Rameshkumar2025}
$g(s)=-v_{\max}s^m/(K_{1/2}^m+s^m)$ and an illustrative surface-heating
flux $g(s)=Qk_0\exp(-E_a/(Rs))$ with the Arrhenius temperature dependence
of chemical kinetics~\cite{FrankKamenetskii1969}. These formulas hold
for $s>0$, with positive parameters and $m\ge1$; both fluxes are extended
by zero for $s\le0$. Their smallest
Lipschitz constants are
\[
 L_{\rm Hill}=\dfrac{v_{\max}(m+1)^2}{4mK_{1/2}}
 \left(\dfrac{m-1}{m+1}\right)^{(m-1)/m}\quad(m>1),
 \qquad L_{\rm Arr}=\dfrac{4Qk_0R}{E_a e^2},
\]
and $L_{\rm Hill}=v_{\max}/K_{1/2}$ for $m=1$. The first law decreases
and the second increases. The energy bound covers both because it
depends only on $L$.

The paper is organized as follows. Section~\ref{sec:wg} defines the WG spaces and scheme.
Section~\ref{sec:instability} explains why smaller steps can amplify
boundary errors. Section~\ref{sec:trace} uses a discrete trace inequality
to prove stability with the new boundary weights.
Section~\ref{sec:errors} estimates the bulk and boundary errors.
Section~\ref{sec:numerics} tests the stability threshold and convergence
rates on the unit disk.

\section{Variational formulation and weak Galerkin method}\label{sec:wg}

\subsection{Weak formulation and assumptions on the Robin flux}

Let $\Omega\subset\R^2$ be a bounded Lipschitz domain with piecewise
$C^1$ boundary $\Gamma=\partial\Omega$. Write
$\gamma:H^1(\Omega)\to H^{1/2}(\Gamma)$ for the trace.
If $g$ in~\eqref{eq:strong} is independent of its last argument we
recover prescribed Neumann data. Write $(\cdot,\cdot)$ and
$\ip{\cdot}{\cdot}_\Gamma$ for the $L^2$ inner products on $\Omega$
and $\Gamma$, with norms $\nr{\cdot}$ and $\nr{\cdot}_\Gamma$.
Unsubscripted angle brackets denote the duality pairing between
$(H^1(\Omega))'$ and $H^1(\Omega)$. We identify $L^2(\Omega)$ with its
dual, so $\ip{z}{v}=(z,v)$ for $z\in L^2(\Omega)$ and $v\in H^1(\Omega)$.

\begin{assumption}\label{ass:data}
Let $\uin\in L^2(\Omega)$ and $f\in L^2(0,T;L^2(\Omega))$. The flux
$g:\Gamma\times(0,T)\times\R\to\R$ is measurable in $(x,t)$ for
each $s\in\R$, with $g(\cdot,\cdot,0)\in L^2(0,T;L^2(\Gamma))$.
For some $L>0$ and a.e.\ $(x,t)$,
\begin{equation}\label{eq:lipschitz}
 |g(x,t,r)-g(x,t,s)|\le L|r-s|\qquad(r,s\in\R).
\end{equation}
\end{assumption}

Set $\mathcal G_t b=g(\cdot,t,b(\cdot))$ for $b\in L^2(\Gamma)$.
We seek $u\in L^2(0,T;H^1(\Omega))\cap C([0,T];L^2(\Omega))$ with
$u_t\in L^2(0,T;(H^1(\Omega))')$, $u(0)=\uin$, and
\begin{equation}\label{eq:weak}
 \ip{u_t}{v}+D(\nabla u,\nabla v)
  =(f,v)+\ip{\mathcal G_t(\gamma u)}{\gamma v}_\Gamma
  \qquad(v\in H^1(\Omega))
\end{equation}
for a.e.\ $t$. The trace inequality~\cite[Thm.~1.5.1.10]{Grisvard1985}
\begin{equation}\label{eq:continuous-trace}
 \nr{\gamma z}_\Gamma^2\le\varepsilon\nr{\nabla z}^2+
       C_\varepsilon\nr z^2\qquad(z\in H^1(\Omega),\ \varepsilon>0)
\end{equation}
with $\varepsilon=D/(2L)$ bounds the pairing of a flux difference
with the trace of the solution difference $z$ by
$(D/2)\nr{\nabla z}^2+C\nr z^2$.
Existence and uniqueness then follow from Liu~\cite[Thm.~1.1]{Liu2011}. See also
Roub\'i\v{c}ek~\cite[Chs.~7--8]{Roubicek2013}.

\subsection{Fitted meshes and weak Galerkin spaces}\label{sec:spaces}

Let $\Th$ be a conforming partition of $\Omega$ into Lipschitz
curvilinear polygons. Each cell $K$ of diameter $h_K$ is star-shaped
with respect to a disk of radius $\rho h_K$ for a fixed $\rho>0$.
Write $h=\max_{K\in\Th}h_K$ and let $\Eh$ denote the set of edges.
The boundary $\Gamma$ is a union of mesh edges.
We integrate on the actual cells and edges. The analysis assumes exact
integration. Unless stated otherwise, we impose no lower bound on the
edge lengths relative to $h_K$.

Following~\cite[Secs.~2.1--2.2]{GuanQueisserZhao2023Curved},
we use restrictions of polynomials in the physical coordinates. Let
$\poly_j(K)$ denote polynomials of total degree at most $j$ on $K$
and $\poly_j(e)=\{p|_e:p\in\poly_j(\R^2)\}$. For an integer $k\ge1$ set
\begin{align*}
 X_h&=\{p\in L^2(\Omega):p|_K\in\poly_k(K)\text{ for all }K\in\Th\},\\
 Y_h&=\prod_{e\in\Eh}\poly_k(e),\qquad V_h=X_h\times Y_h .
\end{align*}
A basis of $\poly_k(e)$ consists of linearly independent polynomial
restrictions. For example, the traces of $1,x,y$ span a space of
dimension three on a curved edge and dimension two on a straight
edge. In $v=(v_0,v_b)\in V_h$, subscripts $0$ and $b$ denote the cell
and edge components, respectively. The edge field $v_b$ is single-valued
on each shared edge and is free on $\Gamma$. It can differ from the
trace of $v_0$ on either side of an interior edge.

Write $\gamma_K p$ for the trace of $p|_K$ from inside $K$. In integrals and norms
on $\partial K$ we leave $\gamma_K$ implicit. On $\Gamma$ an edge
field denotes its restriction to the physical boundary. Let $Q_0$ be the
cellwise $L^2$ projection onto $\poly_k(K)$ and $Q_b$ the edgewise
$L^2$ projection onto $\poly_k(e)$. For $z\in H^1(\Omega)$, $Q_bz$
projects the trace of $z$ on each mesh edge, and we set $Q_hz=(Q_0z,Q_bz)$.

We use $(\cdot,\cdot)_K$ for the cell $L^2$ inner product and
$\ip{\cdot}{\cdot}_S$ for integration on $S=e,\partial K$ or $\Gamma$.
The norm $\nr{\cdot}_S$ is the $L^2(S)$ norm, also for $S=K$.
Volume inner products of piecewise fields are summed over cells.
For $v\in V_h$ the discrete weak gradient $\gw v$ is defined on each $K$ by
$(\gw v)|_K\in[\poly_{k-1}(K)]^2$ and
\begin{equation}\label{eq:weak-gradient}
 (\gw v,\bq)_K=-(v_0,\nabla\cdot\bq)_K+
        \ip{v_b}{\bq\cdot\bn_K}_{\partial K},
 \qquad \bq\in[\poly_{k-1}(K)]^2,
\end{equation}
where $\bn_K$ is the outward unit normal to $K$. For any function $z$
with $z|_K\in H^1(K)$ on every cell, define the cellwise gradient by
\begin{equation}\label{eq:cellwise-gradient}
 (\nabla_h z)|_K=\nabla(z|_K)\qquad(K\in\Th).
\end{equation}
For $v\in V_h$ and $K\in\Th$, define the mismatch
\begin{equation}\label{eq:mismatch}
 d_Kv=v_b|_{\partial K}-\gamma_Kv_0.
\end{equation}
We assign a positive, time-independent weight $\tau_{K,e}$ to each
cell--edge pair $(K,e)$ with $e\subset\partial K$. Thus a shared edge
carries a weight from each adjacent cell. The standard choice is
$\tau_{K,e}=h_K^{-1}$~\cite[Sec.~3]{GuanQueisserZhao2023Curved}.
The minimum boundary weight is
\begin{equation}\label{eq:tau-gamma}
 \tau_\Gamma=\min\{\tau_{K,e}:K\in\Th,\ e\subset\partial K\cap\Gamma\}.
\end{equation}
For $w,v\in V_h$ set
\begin{align}
 s_h(w,v)&=\sum_{K\in\Th}\sum_{e\subset\partial K}
           \tau_{K,e}\ip{d_Kw}{d_Kv}_e,\label{eq:stabilizer}\\
 A_h(w,v)&=D(\gw w,\gw v)+s_h(w,v).\label{eq:bilinear}
\end{align}
We use the seminorms $J_h$, $E_h$ and the norm $\nr{\cdot}_{1,h}$ given by
\begin{equation}\label{eq:energy-norm}
 J_h(v)^2=\sum_K h_K^{-1}\nr{d_Kv}_{\partial K}^2,\qquad
 E_h(v)^2=A_h(v,v),\qquad
 \en v^2=\nr{v_0}^2+E_h(v)^2 .
\end{equation}
Here and below $\sum_K$ means $\sum_{K\in\Th}$. For positive weights,
$E_h(v)=0$ forces $d_Kv=0$ and hence $\nabla_h v_0=\gw v=0$
by~\eqref{eq:weak-gradient}. The single-valued edge field then makes
$v$ a constant pair. For $\tau_{K,e}\ge h_K^{-1}$ we also have
$J_h(v)^2\le s_h(v,v)$. For $p\in X_h$ and $b\in Y_h$, we write
$E_h(p,b):=E_h((p,b))$.
We use $C$ for a generic mesh-independent constant and $a\lesssim b$ for $a\le Cb$. Constants
may depend on $\Omega,D,k,\rho,L$ and fixed stabilization
parameters. The notation $C_T$ allows dependence on $T$ as well.

\subsection{Backward Euler diffusion with an explicit Robin flux}\label{sec:imex}

We apply the WG spatial discretization to~\eqref{eq:weak} and use
backward Euler in time, with diffusion treated implicitly and the
Robin flux evaluated at the previous time level.
Let $\Delta t=T/N$, $t_n=n\Delta t$, $z^n=z(t_n)$ and
$\delta_t z^n=(z^n-z^{n-1})/\Delta t$.
For the nodal rule assume $f\in C([0,T];L^2(\Omega))$ and that each map
$t\mapsto\mathcal G_t b$, $b\in L^2(\Gamma)$, has a representative
in $C([0,T];L^2(\Gamma))$. The continuous representative satisfies the same Lipschitz bound for
every $t\in[0,T]$. Hence, for $b\in C([0,T];L^2(\Gamma))$, the map
$t\mapsto\mathcal G_tb(t)$ is continuous and, by density of a countable
subset of $L^2(\Gamma)$, agrees with the original map for a.e.\ $t$.
Use these representatives to find
$U_h^n=(U_0^n,U_b^n)\in V_h$ for $1\le n\le N$ such that
\begin{equation}\label{eq:imex}
 (\delta_t U_0^n,v_0)+A_h(U_h^n,v)
   =(f^n,v_0)+\ip{\mathcal G_{t_{n-1}}U_b^{n-1}}{v_b}_\Gamma
   \qquad(v\in V_h).
\end{equation}
The explicit flux requires a prescribed initial boundary value.
The fully discrete scheme allows arbitrary initial cell and boundary values.
For $\uin\in H^1(\Omega)$ we use $U_h^0=Q_h\uin$. For general
$\uin\in L^2(\Omega)$ we set $U_0^0=Q_0\uin$ and prescribe $U_b^0|_\Gamma$
separately. Initial interior edge values never enter the method.

The matrix of~\eqref{eq:imex} after multiplication by $\Delta t$ is
symmetric positive definite, with quadratic form
$\nr{v_0}^2+\Delta t\,E_h(v)^2$. One factorization suffices for all
steps. Testing with $(1,1)$ gives the mass balance
\[
 \delta_t\int_\Omega U_0^n\dd x
   =\int_\Omega f^n\dd x+\int_\Gamma\mathcal G_{t_{n-1}}U_b^{n-1}\dd S .
\]

\section{Instability under time refinement}\label{sec:instability}

In~\eqref{eq:imex}, the Robin flux is evaluated at the previous time
level. For $g(s)=-Ls$, the boundary term
$-L\ip{U_b^{n-1}}{U_b^n}_\Gamma$ obtained by testing with $U_h^n$
can be positive when the boundary values reverse sign between steps.
If the flux were evaluated at the new time level, this term would be
$-L\nr{U_b^n}_\Gamma^2\le0$ for every choice of positive weights.

Fix the mesh and the positive weights, and recall the minimum boundary
weight $\tau_\Gamma$ defined in~\eqref{eq:tau-gamma}. For an edge field
with zero cell component, we define
\begin{equation}\label{eq:edge-threshold}
 \mu_h=\min_{\substack{b\in Y_h\\\nr b_\Gamma=1}} E_h(0,b)^2 .
\end{equation}
The interior edge values are free in the minimization. The minimum
is attained because $E_h(0,\cdot)$ is a norm on $Y_h$. Keeping just the
boundary terms in the stabilization gives $\mu_h\ge\tau_\Gamma$.

For $f=0$ and $g(s)=-Ls$, let $\mathbf U^n$ be the vector of all
cell and edge coefficients of $U_h^n$ in a fixed basis of $V_h$.
The \emph{amplification matrix} $\mathsf G_{\Delta t}$ is defined by
$\mathbf U^n=\mathsf G_{\Delta t}\mathbf U^{n-1}$.
A \emph{mode} is a spatial pattern given by an eigenvector of this
matrix. Each time step multiplies its cell and edge coefficients by the
corresponding eigenvalue.

\begin{theorem}[An alternating mode]\label{thm:imex-mode}
Let $f=0$ and $g(s)=-Ls$, $L>0$. The amplification matrix
$\mathsf G_{\Delta t}$ of~\eqref{eq:imex} has real eigenvalues. Let
$\lambda_{\min}(\Delta t)$ denote its smallest eigenvalue. For
polynomial degree $k=1$,
\begin{equation}\label{eq:imex-limit}
 \lambda_{\min}(\Delta t)<-\frac{L}{\tau_\Gamma}
 \quad(\Delta t>0),\qquad
 \lim_{\Delta t\downarrow0}\lambda_{\min}(\Delta t)
     =-\frac{L}{\tau_\Gamma}.
\end{equation}
Thus when $L\ge\tau_\Gamma$ a mode alternates and grows at every
step size. More generally, for every $k\ge1$,
\begin{equation}\label{eq:imex-general}
 \lambda_{\min}(\Delta t)\le-\frac{L}{\mu_h}
 \quad(\Delta t>0),\qquad
 \lim_{\Delta t\downarrow0}\lambda_{\min}(\Delta t)
     =-\frac{L}{\mu_h}.
\end{equation}
If $L<\mu_h$, all eigenvalues lie in $(-1,1)$ for sufficiently small
$\Delta t$ on this mesh.
\end{theorem}

\begin{proof}
For $k=1$, we construct a field on one boundary edge with Rayleigh
quotient $-L/\tau_\Gamma$. Adding a small cell component strictly lowers
this value. A lower bound on the quotient gives both limits.

In the chosen basis, define the step matrix $\mathsf S_{\Delta t}$
and the right-hand side matrix $\mathsf B_{\Delta t}$ by
\begin{align*}
 \mathbf v^\top\mathsf S_{\Delta t}\mathbf w
   &=(w_0,v_0)+\Delta t\,A_h(w,v),\\
 \mathbf v^\top\mathsf B_{\Delta t}\mathbf w
   &=(w_0,v_0)-\Delta t\,L\ip{w_b}{v_b}_\Gamma,
\end{align*}
where $\mathbf w$ and $\mathbf v$ are the coefficient vectors of
$w,v\in V_h$. Multiplying~\eqref{eq:imex} by $\Delta t$ gives
$\mathsf S_{\Delta t}\mathbf U^n
 =\mathsf B_{\Delta t}\mathbf U^{n-1}$.
Both matrices are symmetric because $A_h$ and the $L^2$ inner
products are symmetric. The step matrix is positive definite:
its quadratic form $\nr{v_0}^2+\Delta t\,E_h(v)^2$ vanishes only
if $v_0=0$ and $d_Kv=0$ on every cell, which also forces $v_b=0$.
Let $\mathsf S_{\Delta t}^{1/2}$ denote the symmetric positive definite
square root of $\mathsf S_{\Delta t}$. Then
$\mathsf G_{\Delta t}=\mathsf S_{\Delta t}^{-1}\mathsf B_{\Delta t}$
is similar to the symmetric matrix
\[
 \mathsf C_{\Delta t}
 =\mathsf S_{\Delta t}^{1/2}\mathsf G_{\Delta t}\mathsf S_{\Delta t}^{-1/2}
 =\mathsf S_{\Delta t}^{-1/2}\mathsf B_{\Delta t}\mathsf S_{\Delta t}^{-1/2},
\]
so its eigenvalues are real. The Rayleigh--Ritz minimum principle
(a special case of the Courant--Fischer theorem;
see~\cite[Thm.~8.1.2]{GolubVanLoan2013}) gives
\[
 \lambda_{\min}(\Delta t)
 =\min_{\mathbf y\ne0}
   \frac{\mathbf y^\top\mathsf C_{\Delta t}\mathbf y}{\mathbf y^\top\mathbf y}
 =\min_{\mathbf v\ne0}
   \frac{\mathbf v^\top\mathsf B_{\Delta t}\mathbf v}
        {\mathbf v^\top\mathsf S_{\Delta t}\mathbf v},
\]
where the second equality uses the invertible change of variables
$\mathbf y=\mathsf S_{\Delta t}^{1/2}\mathbf v$.
Substituting the definitions of the two matrices yields
$\displaystyle \lambda_{\min}(\Delta t)=\min\limits_{0\ne v\in V_h}R_{\Delta t}(v)$, where
the generalized Rayleigh quotient is
\begin{equation}\label{eq:imex-rayleigh}
 R_{\Delta t}(v)=
 \frac{\nr{v_0}^2-\Delta t\,L\nr{v_b}_\Gamma^2}
      {\nr{v_0}^2+\Delta t\,E_h(v)^2}.
\end{equation}
Every quotient is less than one, since
\[
 1-R_{\Delta t}(v)
 =\frac{\Delta t\big(E_h(v)^2+L\nr{v_b}_\Gamma^2\big)}
        {\nr{v_0}^2+\Delta t\,E_h(v)^2}>0.
\]
Indeed, a zero numerator would make $v$ a constant pair with
$v_b|_\Gamma=0$, hence $v=0$.

\emph{The edge moment for degree $k=1$.}
Choose a boundary edge $e$ of $K$ with $\tau_{K,e}=\tau_\Gamma$. We look
for an edge field $b$ supported on $e$ with $\gw(0,b)=0$. For $k=1$ the
vector tests in~\eqref{eq:weak-gradient} are constant, so this only
requires $\int_e b\bn_K\dd S=0$. The linear map
$b\mapsto\int_e b\bn_K\dd S$ from $\poly_1(e)$ to $\R^2$ has rank one on a
straight edge, where $\dim\poly_1(e)=2$, and rank at most two on a curved
edge, where $\dim\poly_1(e)=3$. Its kernel is therefore nontrivial. Choose
$b$ in the kernel with $\nr b_e=1$ and extend it by zero to all other
edges. Then $E_h(0,b)^2=\tau_\Gamma$. Since $\mu_h\ge\tau_\Gamma$, this
proves $\mu_h=\tau_\Gamma$.

To see how this field evolves, test~\eqref{eq:imex} with $(0,b)$:
\begin{equation}\label{eq:edge-moment}
 \ip{U_b^n}{b}_e=\ip{\gamma_K U_0^n}{b}_e
             -\frac{L}{\tau_\Gamma}\ip{U_b^{n-1}}{b}_e .
\end{equation}
The coefficient of the old edge moment is independent of $\Delta t$.
The new cell value couples this moment to the rest of the system,
so $(0,b)$ need not be an eigenvector. The proof uses only its Rayleigh
quotient, which is exactly $-L/\tau_\Gamma$ because the cell component is
zero.

To obtain strict inequality, add a small cell component. Take $p\in X_h$
equal to an affine extension of $b|_e$ on $K$ and zero elsewhere. Since
$\gw(0,b)=0$ and $b$ is supported on $e$, the only cross term in the energy is
$2\varepsilon s_h((p,0),(0,b))=-2\varepsilon\tau_\Gamma\nr b_e^2$. With
$\nr b_e=1$ this gives
\[
 E_h(\varepsilon p,b)^2
 =(1-2\varepsilon)\tau_\Gamma+\varepsilon^2E_h(p,0)^2,
 \qquad
 R_{\Delta t}(\varepsilon p,b)
 =-\frac{L}{\tau_\Gamma}(1+2\varepsilon)+O(\varepsilon^2)
\]
for fixed $\Delta t$. Hence, for sufficiently small $\varepsilon>0$,
\[
 \lambda_{\min}(\Delta t)
 \le R_{\Delta t}(\varepsilon p,b)
 <-\frac{L}{\tau_\Gamma}.
\]
This proves the first assertion of~\eqref{eq:imex-limit}.

\emph{The limit for arbitrary degree.}
For a minimizer in~\eqref{eq:edge-threshold},
$R_{\Delta t}(0,b)=-L/\mu_h$, which gives the upper bound
in~\eqref{eq:imex-general}. To bound the quotient from below, choose $C_h>0$ with $E_h(p,0)^2\le C_h\nr p^2$ for all $p\in X_h$.
This is possible on a fixed mesh. For any $\delta>0$, by \eqref{eq:edge-threshold}
\begin{equation}\label{eq:imex-fixed-trace}
 \nr{v_b}_\Gamma^2\le\frac{E_h(0,v_b)^2}{\mu_h}
 \le\frac{(1+\delta)E_h(v)^2+
           (1+\delta^{-1})C_h\nr{v_0}^2}{\mu_h}.
\end{equation}
For the second inequality, write $(0,v_b)=v-(v_0,0)$ and apply
the triangle and Young inequalities:
\[
 \begin{aligned}
 E_h(0,v_b)^2
 &\le\big(E_h(v)+E_h(v_0,0)\big)^2\\
 &\le(1+\delta)E_h(v)^2+(1+\delta^{-1})E_h(v_0,0)^2.
 \end{aligned}
\]
Set $\delta=2C_h(L/\mu_h)\Delta t$ and take $\Delta t$ so small that
$\delta\le1$. Then $\Delta t\,L(1+\delta^{-1})C_h/\mu_h=(1+\delta)/2$,
so~\eqref{eq:imex-fixed-trace} gives
\[
 \nr{v_0}^2-\Delta t\,L\nr{v_b}_\Gamma^2
 \ge\frac{1-\delta}{2}\nr{v_0}^2
      -\Delta t(1+\delta)\frac{L}{\mu_h}E_h(v)^2.
\]
Dividing by the denominator in~\eqref{eq:imex-rayleigh} yields
$R_{\Delta t}(v)\ge-(1+\delta)L/\mu_h$ uniformly in $v$.
Since $\delta\to0$ as $\Delta t\downarrow0$, this and the upper bound
in~\eqref{eq:imex-general} prove both limits. If $L<\mu_h$, take $\Delta t$ small enough that
$(1+\delta)L/\mu_h<1$; the eigenvalues then lie in $(-1,1)$.
\end{proof}

\begin{remark}[Dependence on the boundary geometry]\label{rem:boundary-geometry}
If a minimum-weight edge is straight, \eqref{eq:imex-limit}
holds for any $k$. Choose $b\in\poly_k(e)$ of unit norm orthogonal
to $\poly_{k-1}(e)$ and extend it by zero on other edges.
Then $\gw(0,b)=0$ since $\bq\cdot\bn_K\in\poly_{k-1}(e)$.
Choose $p$ by extending $b|_e$ to a degree-$k$ polynomial on $K$.
The same perturbation argument applies.

On the unit disk meshes in Section~\ref{sec:numerics}, each boundary
cell has a single circular arc and $\mu_h>\tau_\Gamma$ for $k\ge2$.
Indeed, equality would force the minimizing field to vanish on all
interior edges and have zero weak gradient. On an arc $\bn=(x,y)$.
The normal traces of $[\poly_{k-1}(K)]^2$ span $\poly_k(e)$ since
every nonconstant monomial contains $x$ or $y$ and $1=x^2+y^2$ on
the arc. Equation~\eqref{eq:weak-gradient} would force $b$ to be
orthogonal to itself on every arc, contradicting $\nr b_\Gamma=1$.
\end{remark}

\begin{remark}[Growth over a fixed time interval]\label{rem:fixed-time-growth}
For $L>\mu_h$, the amplitude of the smallest-eigenvalue mode grows by
at least $(L/\mu_h)^N$ over $N=T/\Delta t$ steps. For an upper bound,
take $\delta=C_h\Delta t$ in~\eqref{eq:imex-fixed-trace} to obtain
\[
 \Delta t\,\mu_h\nr{v_b}_\Gamma^2
 \le (1+C_h\Delta t)\big(\nr{v_0}^2+\Delta t\,E_h(v)^2\big).
\]
By~\eqref{eq:imex-general} and~\eqref{eq:imex-rayleigh},
$L/\mu_h\le|\lambda_{\min}|\le(1+C_h\Delta t)L/\mu_h$ for every $\Delta t>0$.
At $L=\mu_h$, $|\lambda_{\min}|^N\le e^{C_hT}$ for all $N\ge1$,
while the accumulated energy bound in Corollary~\ref{cor:imex-threshold} fails.
\end{remark}

\begin{remark}[The exact step-size limit for decay]\label{rem:critical-step}
Let $f=0$, $g(s)=-Ls$ and $L<\mu_h$. Every mode decays if and only if
$\Delta t<\Delta t_*$, where
\begin{equation}\label{eq:critical-step}
 \Delta t_*=\frac{2}{\sigma_h},\qquad
 \sigma_h=\max_{\substack{v\in V_h\\ \nr{v_0}=1}}
       \big(L\nr{v_b}_\Gamma^2-E_h(v)^2\big).
\end{equation}
To see this, recall from the proof of Theorem~\ref{thm:imex-mode} that
all eigenvalues are less than one. Hence every mode decays if and only
if $\lambda_{\min}(\Delta t)>-1$. By~\eqref{eq:imex-rayleigh}, this means
\[
 2\nr{v_0}^2>\Delta t\big(L\nr{v_b}_\Gamma^2-E_h(v)^2\big)
 \qquad(0\ne v\in V_h).
\]
If $v_0=0$, the right side is negative because $L<\mu_h$. If $v_0\ne0$,
scaling to $\nr{v_0}=1$ turns the condition into $\Delta t\,\sigma_h<2$.
At $\Delta t=\Delta t_*$ we have $R_{\Delta t}(v)\ge-1$ for all $v\ne0$,
with equality at a maximizer in~\eqref{eq:critical-step}, so the smallest
eigenvalue equals $-1$. For larger steps the quotient at this maximizer
is below $-1$, and hence so is the smallest eigenvalue.

To justify the maximum in~\eqref{eq:critical-step}, note that
\eqref{eq:edge-threshold} bounds the part quadratic in $v_b$ by
$-(1-L/\mu_h)E_h(0,v_b)^2$, while
the other terms grow at most linearly in $v_b$, uniformly over
$\nr{v_0}=1$. Since $E_h(0,\cdot)$ is a norm, the expression tends
to $-\infty$ as the edge coefficients grow, uniformly over the compact
unit sphere $\nr{v_0}=1$ in $X_h$. Continuity therefore ensures that
the maximum is attained. A normalized constant pair gives
$\sigma_h\ge L|\Gamma|/|\Omega|>0$.
\end{remark}

\begin{remark}[Nonlinear flux]\label{rem:nonlinear-flux}
For $g(s)=-L\tanh s$ with $f=0$, let $\Phi_{\Delta t}$ be the
one-step map on coefficient vectors, so
$\mathbf U^n=\Phi_{\Delta t}(\mathbf U^{n-1})$ and $\Phi_{\Delta t}(0)=0$.
Its derivative at zero describes the first-order response to a
perturbation $\mathbf Z$ of the previous state:
\[
 \Phi_{\Delta t}'(0)\mathbf Z
 =\lim_{\varepsilon\to0}
   \frac{\Phi_{\Delta t}(\varepsilon\mathbf Z)}{\varepsilon}
 =\mathsf G_{\Delta t}\mathbf Z .
\]
Indeed, on the fixed mesh the boundary trace space is finite
dimensional, so $\nr b_{L^\infty(\Gamma)}\le C_h\nr b_\Gamma$ and
\[
 \nr{\tanh b-b}_\Gamma\le C\nr b_{L^\infty(\Gamma)}^2\nr b_\Gamma
 \le C C_h^2\nr b_\Gamma^3 .
\]
The step matrix $\mathsf S_{\Delta t}$ is
positive definite, hence invertible, so
$\Phi_{\Delta t}(\varepsilon\mathbf Z)=\varepsilon\mathsf G_{\Delta t}\mathbf Z
+O(\varepsilon^3)$ on the fixed mesh. Since $\tanh'(0)=1$, the
linearized step has flux $g(s)=-Ls$ and amplification matrix
$\mathsf S_{\Delta t}^{-1}\mathsf B_{\Delta t}=\mathsf G_{\Delta t}$,
as in Theorem~\ref{thm:imex-mode}.
\end{remark}

\section{Boundary stabilization and uniform energy stability}\label{sec:trace}

The fixed-mesh estimate~\eqref{eq:imex-fixed-trace} contains a
constant $C_h$ that can grow under refinement. We now obtain a
bound uniform in $h$ and $\Delta t$. In this section we assume
$\tau_{K,e}\ge h_K^{-1}$, except in the final fixed-mesh result.

\subsection{A trace inequality for the edge unknown}

Recall that $\Omega$ is a bounded Lipschitz domain with piecewise
$C^1$ boundary $\Gamma=\partial\Omega$, and $\bn$ denotes its
outward unit normal, defined a.e.\ on $\Gamma$.
By Grisvard~\cite[Lemma~1.5.1.9]{Grisvard1985}, there exist
$\mathbf m\in C^1(\overline\Omega;\R^2)$ and $\delta>0$ such that
$\mathbf m\cdot\bn\ge\delta$ a.e.\ on $\Gamma$. Set
$\bx=\mathbf m/\delta$, so that $\bx\cdot\bn\ge1$ a.e.\ on $\Gamma$, and define
\begin{equation}\label{eq:trace-constants}
 M=\nr{\bx}_{L^\infty(\Omega)},\qquad
 C_0=\nr{\nabla\cdot\bx}_{L^\infty(\Omega)} .
\end{equation}
For a disk with center $x_c$ and radius $R_\Omega$, the choice
$\bx(x)=(x-x_c)/R_\Omega$ gives $M=1$.
We apply the divergence argument cellwise, retaining the mismatch
between the independent edge value and the trace of the cell value.

\begin{lemma}[Discrete trace inequality]\label{lem:wg-trace}
There is a constant $C_1$ independent of the mesh and the weights in
\eqref{eq:stabilizer} such that, for every $v\in V_h$,
\begin{equation}\label{eq:wg-trace}
 \nr{v_b}_\Gamma^2
 \le C_0\nr{v_0}^2+C_1\nr{v_0}E_h(v)
                  +M\sum_K\nr{d_Kv}_{\partial K}^2 .
\end{equation}
Consequently, for every $\varepsilon>0$,
\begin{equation}\label{eq:wg-trace-eps}
 \nr{v_b}_\Gamma^2\le
 (\varepsilon+Mh)E_h(v)^2+
 \left(C_0+\frac{C_1^2}{4\varepsilon}\right)\nr{v_0}^2 .
\end{equation}
\end{lemma}

\begin{proof}
Since $v_b$ is single-valued, the contributions of $v_b^2\bx\cdot\bn_K$
cancel on every interior edge. By~\eqref{eq:mismatch},
$v_b=\gamma_Kv_0+d_Kv$ on $\partial K$, so
$v_b^2=v_0^2+2v_0d_Kv+(d_Kv)^2$, with $\gamma_K$ left implicit.
The product rule gives
$\nabla\cdot(v_0^2\bx)=(\nabla\cdot\bx)v_0^2+2v_0\bx\cdot\nabla v_0$.
Applying the divergence theorem cellwise and using
$\bx\cdot\bn\ge1$ on $\Gamma$ yields
\begin{align}
 \nr{v_b}_\Gamma^2
 &\le\sum_K\int_{\partial K} v_b^2\bx\cdot\bn_K\dd S\notag\\
 &=\sum_K\int_K\big((\nabla\cdot\bx)v_0^2+
                   2v_0\bx\cdot\nabla v_0\big)\dd x\notag\\
 &\quad+\sum_K\int_{\partial K}
        \big(2v_0d_Kv+(d_Kv)^2\big)\bx\cdot\bn_K\dd S .
 \label{eq:trace-identity}
\end{align}
Apply the polynomial inverse trace
estimate~\cite[Lemma~2.4]{GuanQueisserZhao2023Curved} to the vector
$\bq=(v_0|_K,0)^\top$ and sum over $K$. This gives
$\sum_K h_K\nr{v_0}_{\partial K}^2\lesssim\nr{v_0}^2$.
Hence, using the definition of $J_h$ in~\eqref{eq:energy-norm},
the mixed edge term is bounded by
\[
 2M\left(\sum_K h_K\nr{v_0}_{\partial K}^2\right)^{1/2}J_h(v)
 \lesssim \nr{v_0}J_h(v).
\]
For the mixed volume term we use the cell gradient
estimate~\cite[Lemma~2.8]{GuanQueisserZhao2023Curved}. Taking
$\bq=\nabla v_0$ on $K$ in~\eqref{eq:weak-gradient} gives
\[
 \begin{aligned}
 \nr{\nabla v_0}_K^2
 &=(\gw v,\nabla v_0)_K
     -\ip{d_Kv}{\nabla v_0\cdot\bn_K}_{\partial K}\\
 &\le\big(\nr{\gw v}_K
       +C h_K^{-1/2}\nr{d_Kv}_{\partial K}\big)\nr{\nabla v_0}_K.
 \end{aligned}
\]
The last line uses Cauchy--Schwarz and the inverse trace estimate
for $\nabla v_0$. Dividing by $\nr{\nabla v_0}_K$ when nonzero,
combining the cell bounds in $L^2(\Omega)$, and using~\eqref{eq:cellwise-gradient} and
\eqref{eq:energy-norm} yields
$\nr{\nabla_h v_0}\lesssim\nr{\gw v}+J_h(v)\lesssim E_h(v)$.
In~\eqref{eq:trace-identity}, the mixed volume term is at most
$2M\nr{v_0}\nr{\nabla_h v_0}$, and the squared mismatch term is
at most $M\sum_K\nr{d_Kv}_{\partial K}^2$. These bounds prove
\eqref{eq:wg-trace}. Finally,
\[
 C_1\nr{v_0}E_h(v)
 \le\varepsilon E_h(v)^2+\frac{C_1^2}{4\varepsilon}\nr{v_0}^2,
 \qquad
 \sum_K\nr{d_Kv}_{\partial K}^2\le hJ_h(v)^2\le hE_h(v)^2,
\]
which gives~\eqref{eq:wg-trace-eps}.
\end{proof}

In particular $\nr{v_b}_\Gamma\lesssim\en v$ uniformly.

\subsection{Increasing the weights only on the physical boundary}

Our choice on meshes with comparable neighboring cell diameters is
\begin{equation}\label{eq:local-weight}
 \tau_{K,e}=
 \begin{cases}
    h_K^{-1},& e\text{ interior},\\
    \max\{h_K^{-1},\,L/\theta\},& e\subset\Gamma .
 \end{cases}
\end{equation}
Here $0<\theta<1$ is fixed. For example, $\theta=1/2$ makes
every boundary weight at least $2L$. The rule leaves every weight
unchanged if $Lh_K\le\theta$ on the boundary cells.

\begin{proposition}[Boundary stabilization]\label{prop:local-weight}
Suppose there exists a constant $\kappa\ge1$, independent of the mesh,
such that $\kappa^{-1}\le h_K/h_{K'}\le\kappa$ whenever $K$ and $K'$
share an edge.
For~\eqref{eq:local-weight} there are $0<c\le1$ and $\omega_L\ge0$,
independent of $h$, such that
\begin{equation}\label{eq:imex-trace}
 E_h(v)^2-L\nr{v_b}_\Gamma^2\ge cE_h(v)^2-\omega_L\nr{v_0}^2
 \qquad(v\in V_h).
\end{equation}
\end{proposition}

\begin{proof}
Lemma~\ref{lem:wg-trace} alone does not suffice, because its last term
also contains the mismatches on interior edges, where the weights are not
increased. We therefore bound the trace of the cell function $v_0$
on $\Gamma$ and use comparable diameters to control its jumps.

On an edge $e$ shared by $K$ and $K'$, written $e=K\cap K'$ and counted once,
let $v_0$ and $v_0'$ denote the traces from $K$ and $K'$, respectively.
On boundary edges we use the interior trace of $v_0$. Choose
$\bn_e=\bn_K$ on each interior edge; the adjacent cell has normal
$-\bn_e$. The divergence theorem therefore gives
\[
 \begin{aligned}
 \int_\Gamma v_0^2\bx\cdot\bn\dd S
 &=\sum_K\int_K\big((\nabla\cdot\bx)v_0^2
                    +2v_0\bx\cdot\nabla v_0\big)\dd x\\
 &\quad-\sum_{e=K\cap K'}\int_e
             \big(v_0^2-(v_0')^2\big)\bx\cdot\bn_e\dd S.
 \end{aligned}
\]
Use $\bx\cdot\bn\ge1$, $|\bx\cdot\bn_e|\le M$, and
$v_0^2-(v_0')^2=(v_0-v_0')(v_0+v_0')$. The cell-gradient bound
in the proof of Lemma~\ref{lem:wg-trace} then gives
\[
 \nr{v_0}_\Gamma^2\lesssim \nr{v_0}^2+\nr{v_0}E_h(v)
    +\sum_{e=K\cap K'}\int_e |v_0-v_0'|\,|v_0+v_0'|\dd S .
\]
Since $v_0-v_0'=(v_0-v_b)-(v_0'-v_b)$, weighted Cauchy--Schwarz
on each edge, followed by summation, gives
\[
 \begin{aligned}
 \sum_{e=K\cap K'}\frac{\nr{v_0-v_0'}_e^2}{h_K+h_{K'}}
 &\le\sum_{e=K\cap K'}\left(
       \frac{\nr{v_0-v_b}_e^2}{h_K}
       +\frac{\nr{v_0'-v_b}_e^2}{h_{K'}}\right)\\
 &\le\sum_K h_K^{-1}\nr{d_Kv}_{\partial K}^2=J_h(v)^2.
 \end{aligned}
\]
The last line uses~\eqref{eq:mismatch} and~\eqref{eq:energy-norm};
it also includes the nonnegative boundary-edge contributions.
Using $(v_0+v_0')^2\le2(v_0^2+(v_0')^2)$ and
$h_K+h_{K'}\le(1+\kappa)h_K$, and the analogous bound with $K'$,
the polynomial inverse trace estimate~\cite[Lemma~2.4]{GuanQueisserZhao2023Curved}
gives
\[
 \sum_{e=K\cap K'}(h_K+h_{K'})\nr{v_0+v_0'}_e^2
 \lesssim\sum_K h_K\nr{v_0}_{\partial K}^2\lesssim\nr{v_0}^2 .
\]
Applying weighted Cauchy--Schwarz to the remaining jump term gives
\[
 \begin{aligned}
 \sum_e\int_e|v_0-v_0'|\,|v_0+v_0'|\dd S
 &\le\left(\sum_e\frac{\nr{v_0-v_0'}_e^2}{h_K+h_{K'}}\right)^{1/2}
       \left(\sum_e(h_K+h_{K'})\nr{v_0+v_0'}_e^2\right)^{1/2}\\
 &\lesssim J_h(v)\nr{v_0}\lesssim E_h(v)\nr{v_0}.
 \end{aligned}
\]
Consequently $\nr{v_0}_\Gamma^2\le C_{\mathrm{tr}}
\big(\nr{v_0}^2+\nr{v_0}E_h(v)\big)$.
For any $\delta>0$ we now have
\[
 L\nr{v_b}_\Gamma^2
 \le (1+\delta)L\nr{v_b-v_0}_\Gamma^2
      +C_\delta L\big(\nr{v_0}^2+\nr{v_0}E_h(v)\big).
\]
Here $C_\delta=(1+\delta^{-1})C_{\mathrm{tr}}$, where $C_{\mathrm{tr}}$
is independent of $h$ and $\delta$. This follows from Young's inequality
applied to $v_b=(v_b-v_0)+v_0$.
Choose $\delta$ so that $a=1-(1+\delta)\theta>0$. By~\eqref{eq:local-weight},
$L\le\theta\tau_{K,e}$ on every boundary edge, so the first term is at most $(1-a)s_h(v,v)\le(1-a)E_h(v)^2$.
For the mixed term, Young's inequality gives
\[
 C_\delta L\nr{v_0}E_h(v)
 \le\frac a2 E_h(v)^2+\frac{C_\delta^2L^2}{2a}\nr{v_0}^2.
\]
Thus~\eqref{eq:imex-trace} holds with $c=a/2$ and
$\omega_L=C_\delta L+C_\delta^2L^2/(2a)$, both independent of $h$.
\end{proof}

For $g(s)=-Ls$, \eqref{eq:local-weight} gives $\mu_h\ge\tau_\Gamma\ge L/\theta$.
Hence $\lim_{\Delta t\downarrow0}|\lambda_{\min}(\Delta t)|=L/\mu_h\le\theta<1$
by~\eqref{eq:imex-general}. Also, \eqref{eq:imex-trace} gives
$\sigma_h\le\omega_L$, so the critical step from
Remark~\ref{rem:critical-step} satisfies $\Delta t_*\ge2/\omega_L$
uniformly in $h$.

\begin{remark}[Meshes without comparable neighboring diameters]
On any mesh satisfying Section~\ref{sec:spaces}, the global choice
$\tau_{K,e}=\max\{h_K^{-1},2ML\}$, with $M$ defined
in~\eqref{eq:trace-constants}, gives~\eqref{eq:imex-trace} with
$c=1/4$ and $\omega_L=LC_0+L^2C_1^2$. This holds because in~\eqref{eq:wg-trace}
we have $LM\sum_K\nr{d_Kv}_{\partial K}^2\le s_h(v,v)/2$ and
$LC_1\nr{v_0}E_h(v)\le E_h(v)^2/4+L^2C_1^2\nr{v_0}^2$.
\end{remark}

\subsection{Uniform stability over finite time intervals}

Because the flux is explicit, the estimate must also control the
previous boundary value.
Define
\begin{equation}\label{eq:X}
 X(v)=\nr{v_0}^2+\Delta t\,L\nr{v_b}_\Gamma^2 .
\end{equation}
This quantity ignores interior edge values, which do not enter
the right side of~\eqref{eq:imex}.

\begin{theorem}[Finite-time energy stability for every step size]\label{thm:imex-stability}
Assume~\eqref{eq:imex-trace} with $c,\omega_L$ independent of $h$
and let $e_h^n=(e_0^n,e_b^n)\in V_h$
satisfy, for $1\le n\le N$,
\begin{equation}\label{eq:imex-stability-equation}
 (\delta_t e_0^n,v_0)+A_h(e_h^n,v)
   =\ip{b^n}{v_b}_\Gamma+\mathcal L_n(v)\qquad(v\in V_h),
\end{equation}
where $b^n\in L^2(\Gamma)$ and $\mathcal L_n\in V_h'$, with
$\nr{b^n}_\Gamma\le L\nr{e_b^{n-1}}_\Gamma$.
For each $n$, let $r_n\ge0$ be an upper bound for the load or residual
$\mathcal L_n$ in the sense that $|\mathcal L_n(v)|\le r_n\en v$
for every $v\in V_h$. Then
\begin{equation}\label{eq:imex-stability}
 \max_{0\le n\le N}X(e_h^n)
  +\Delta t\sum_{n=1}^N\en{e_h^n}^2
 \le C_T\left(X(e_h^0)+\Delta t\sum_{n=1}^N r_n^2\right)
\end{equation}
for every $\Delta t=T/N$, $N\ge1$, with $C_T$ independent of $h$ and $\Delta t$.
\end{theorem}
\begin{proof}
Put $X_n=X(e_h^n)$ and $\Lambda=1+(1+\omega_L)\Delta t$.
By~\eqref{eq:imex-trace},
$L\nr{v_b}_\Gamma^2\le(1-c)E_h(v)^2+\omega_L\nr{v_0}^2$. Hence
\[
 \begin{aligned}
 X(v)+c\Delta t\,\en v^2
 &\le\big(1+(c+\omega_L)\Delta t\big)\nr{v_0}^2+\Delta t\,E_h(v)^2\\
 &\le \Lambda\big(\nr{v_0}^2+\Delta t\,E_h(v)^2\big),
 \end{aligned}
\]
where $c\le1$ was used. Taking $v=e_h^n$ in~\eqref{eq:imex-stability-equation},
multiplying by $\Delta t$, and
using~\eqref{eq:energy-norm} gives
\[
 \nr{e_0^n}^2+\Delta t\,E_h(e_h^n)^2
 =(e_0^{n-1},e_0^n)+\Delta t\ip{b^n}{e_b^n}_\Gamma
      +\Delta t\,\mathcal L_n(e_h^n).
\]
The old cell and edge terms satisfy
\[
 (e_0^{n-1},e_0^n)+\Delta t\ip{b^n}{e_b^n}_\Gamma
 \le\nr{e_0^{n-1}}\nr{e_0^n}
    +\Delta t\,L\nr{e_b^{n-1}}_\Gamma\nr{e_b^n}_\Gamma
 \le\sqrt{X_{n-1}X_n}.
\]
The last step is the Cauchy--Schwarz inequality in $\R^2$. Multiply the
tested identity by $\Lambda$ and bound its left side from below by the
first estimate. Using $|\mathcal L_n(e_h^n)|\le r_n\en{e_h^n}$ and
Young's inequality gives
\begin{align*}
 X_n+c\Delta t\,\en{e_h^n}^2
 &\le\Lambda\left(\sqrt{X_{n-1}X_n}
                      +\Delta t\,r_n\en{e_h^n}\right)\\
 &\le \tfrac12\big(X_n+c\Delta t\,\en{e_h^n}^2\big)
       +\tfrac{\Lambda^2}{2}\big(X_{n-1}+\Delta t\,r_n^2/c\big).
\end{align*}
Subtract the first term on the right, multiply by $2\Lambda^{-2n}$
and sum through any step $m\le N$ to obtain
\[
 \Lambda^{-2m}X_m+c\Delta t\sum_{n=1}^m\Lambda^{-2n}\en{e_h^n}^2
 \le X_0+\frac{\Delta t}{c}\sum_{n=1}^m\Lambda^{-2(n-1)}r_n^2 .
\]
Bound $X_m$ for every $m$ and the sum for $m=N$. Since
$\Lambda^{2N}\le\exp(2(1+\omega_L)T)$, this proves~\eqref{eq:imex-stability}.
\end{proof}

\begin{remark}[Application to the WG scheme]\label{rem:imex-application}
To apply Theorem~\ref{thm:imex-stability} to~\eqref{eq:imex}, take $e_h^n=U_h^n$ and
$b^n=\mathcal G_{t_{n-1}}U_b^{n-1}-\mathcal G_{t_{n-1}}0$.
The remaining load is
\[
 \mathcal L_n(v)=(f^n,v_0)+\ip{\mathcal G_{t_{n-1}}0}{v_b}_\Gamma.
\]
Lemma~\ref{lem:wg-trace} gives
$r_n\lesssim\nr{f^n}+\nr{\mathcal G_{t_{n-1}}0}_\Gamma$.

Under the mesh assumption of Proposition~\ref{prop:local-weight}, the
boundary weights~\eqref{eq:local-weight} give~\eqref{eq:imex-stability}
without a time-step restriction. The constant $C_T$ may grow with $T$.
For $g(s)=-Ls$, decay of every mode still requires
$\Delta t<\Delta t_*$ by Remark~\ref{rem:critical-step}, with
$\Delta t_*$ defined in~\eqref{eq:critical-step}.
\end{remark}

\subsection{The sharp threshold on a fixed mesh}

\begin{corollary}[Sharp energy stability threshold]\label{cor:imex-threshold}
Fix polynomial degree $k\ge1$, the mesh, positive weights, $T>0$ and $L>0$.
For differences $e_h^n$ of solutions of~\eqref{eq:imex} with the
same source and the same flux law, the estimate
\begin{equation}\label{eq:imex-fixed-stability}
 \max_{0\le n\le N}X(e_h^n)+\Delta t\sum_{n=1}^N\en{e_h^n}^2
 \le C_{T,h}X(e_h^0)
\end{equation}
holds uniformly in $N$, the initial states and the common source
for all fluxes with Lipschitz constant at most $L$ if and only if
$\mu_h>L$. The same equivalence holds for each of the two laws
$g(s)=-Ls$ and $g(s)=-L\tanh s$ separately. For $k=1$ the
condition is exactly $\tau_\Gamma>L$, with $\tau_\Gamma$ defined
in~\eqref{eq:tau-gamma}.
\end{corollary}
\begin{proof}
For $\mu_h>L$, choose $\delta>0$ with $(1+\delta)L<\mu_h$
in~\eqref{eq:imex-fixed-trace}. This gives~\eqref{eq:imex-trace}
with constants allowed to depend on the fixed mesh. The proof of
Theorem~\ref{thm:imex-stability} with $r_n=0$ applies to every
law in the class.

Conversely, suppose $\mu_h\le L$ and set $f=0$. Compare the linear
solution with the zero solution, so their difference $e_h^n$ is the
linear solution itself. For each $N$, take an eigenvector
$v$ for $\lambda_{\min}\le-1$ in Theorem~\ref{thm:imex-mode}.
Equation~\eqref{eq:imex-rayleigh} implies
$2\nr{v_0}^2\le\Delta t\,L\nr{v_b}_\Gamma^2$, so
\[
 0<X(v)\le\tfrac32\Delta t\,L\nr{v_b}_\Gamma^2
 \le C_h'\Delta t\,\en v^2
\]
by~\eqref{eq:imex-fixed-trace} with $\delta=1$. Here $X(v)>0$, since
$X(v)=0$ would give $R_{\Delta t}(v)=0$. Taking $e_h^0=v$ gives
$e_h^n=\lambda_{\min}^n v$. Since $|\lambda_{\min}|\ge1$ and $N\Delta t=T$,
\[
 \Delta t\sum_{n=1}^N\en{e_h^n}^2
 \ge T\en v^2\ge \frac{N}{C_h'}X(v).
\]
This contradicts~\eqref{eq:imex-fixed-stability} as $N\to\infty$,
including at $\mu_h=L$.

For the nonlinear law, first fix $N$ and take $e_h^0=\varepsilon v$,
again comparing with zero.
Since the update fixes zero, the linearization in
Remark~\ref{rem:nonlinear-flux} and the chain rule give
$e_h^n/\varepsilon\to\lambda_{\min}^n v$ as $\varepsilon\to0$
for every $0\le n\le N$. Dividing~\eqref{eq:imex-fixed-stability}
by $\varepsilon^2$ and passing to this limit would give the same
bound for the linearized solution with the same $C_{T,h}$ for all
$N$. Now letting $N\to\infty$ gives the contradiction above.
\end{proof}

\section{Error estimates}\label{sec:errors}

We use the boundary weights~\eqref{eq:local-weight} under the mesh
condition of Proposition~\ref{prop:local-weight}. The proof uses
only~\eqref{eq:imex-trace} and
$h_K^{-1}\le\tau_{K,e}\lesssim h_K^{-1}$, the latter following
from $h_K\le\operatorname{diam}(\Omega)$ for fixed $L,\theta$.
Constants in the error bounds may also depend on the stated
solution norms and regularity constants.

\subsection{Consistency on curved cells}

Let $\Ph$ be the cellwise $L^2$ projection of vector fields onto
$[\poly_{k-1}(K)]^2$.
For $z\in H^1(\Omega)$ and $K\in\Th$, the weak gradient
identity~\cite[Lemma~2.6]{GuanQueisserZhao2023Curved} reads
\begin{equation}\label{eq:commutator}
 (\gw Q_hz,\bq)_K=(\Ph\nabla z,\bq)_K+
    \ip{Q_bz-z}{\bq\cdot\bn_K}_{\partial K},
 \quad \bq\in[\poly_{k-1}(K)]^2 .
\end{equation}
The last term vanishes on straight edges. On a curved edge $e$,
$\bq\cdot\bn_K$ may lie outside $\poly_k(e)$.

Introduce the shifted bilinear form $B_h(w,v)=A_h(w,v)+(w_0,v_0)$,
so $B_h(v,v)=\en v^2$. For $z\in H^2(\Omega)$ and $v\in V_h$,
\begin{align}
 B_h(Q_hz,v)
 &=(-D\Delta z+z,v_0)+\ip{D\partial_n z}{v_b}_\Gamma
                      +\res(z;v),\label{eq:consistency}\\
 \res(z;v)&=-D\sum_K\ip{(\nabla z-\Ph\nabla z)\cdot\bn_K}
                          {d_Kv}_{\partial K}\notag\\
 &\quad+D\sum_K\ip{Q_bz-z}{\gw v\cdot\bn_K}_{\partial K}
                   +s_h(Q_hz,v).\label{eq:residual}
\end{align}
To see this, take $\bq=\gw v$ in~\eqref{eq:commutator} and use
\eqref{eq:weak-gradient} with $\bq=\Ph\nabla z$ to write
\[
 (\Ph\nabla z,\gw v)_K=(\nabla z,\nabla v_0)_K+
             \ip{d_Kv}{\Ph\nabla z\cdot\bn_K}_{\partial K}.
\]
Integration by parts and $v_0=v_b-d_Kv$ on $\partial K$ give
\[
 (\nabla z,\nabla v_0)_K=-(\Delta z,v_0)_K
   +\ip{\partial_{\bn_K}z}{v_b}_{\partial K}
   -\ip{\partial_{\bn_K}z}{d_Kv}_{\partial K},
 \qquad \partial_{\bn_K}z=\nabla z\cdot\bn_K .
\]
Summing over $K$, the terms with $v_b$ cancel on interior edges and leave
the integral over $\Gamma$ in~\eqref{eq:consistency}. The terms with $d_Kv$
combine to the first term in~\eqref{eq:residual}.

\begin{lemma}[Approximation and residual estimates]\label{lem:approximation}
For $1\le j\le k$ and $z\in H^{j+1}(\Omega)$, the projections satisfy
\begin{subequations}\label{eq:approx}
\begin{align}
 \nr{z-Q_0z}+h\nr{\nabla z-\gw Q_hz}
       &\lesssim h^{j+1}\nr{z}_{H^{j+1}(\Omega)},\label{eq:approx-cell}\\
 \sum_K h_K^{-1}\big(\nr{Q_bz-z}_{\partial K}^2+
                  \nr{d_KQ_hz}_{\partial K}^2\big)
       &\lesssim h^{2j}\nr{z}_{H^{j+1}(\Omega)}^2,\label{eq:approx-edge}\\
 \sum_K h_K\big(\nr{\nabla z-\Ph\nabla z}_{\partial K}^2+
           \nr{\nabla z-\gw Q_hz}_{\partial K}^2\big)
       &\lesssim h^{2j}\nr{z}_{H^{j+1}(\Omega)}^2.\label{eq:approx-gradient}
\end{align}
\end{subequations}
In addition, for every $v\in V_h$,
\begin{equation}\label{eq:residual-bound}
 |\res(z;v)|\lesssim h^j\nr{z}_{H^{j+1}(\Omega)} E_h(v).
\end{equation}
\end{lemma}
\begin{proof}
For~\eqref{eq:approx}, use two estimates on each cell,
\begin{align*}
 \nr{z-Q_0z}_K+h_K\nr{\nabla(z-Q_0z)}_K
   &\lesssim h_K^{j+1}\nr z_{H^{j+1}(K)},\\
 \nr{\nabla z-\Ph\nabla z}_K+h_K\nr{\nabla(\nabla z-\Ph\nabla z)}_K
   &\lesssim h_K^{j}\nr z_{H^{j+1}(K)}.
\end{align*}
For $j=k$ these are~\cite[Lemma~2.5]{GuanQueisserZhao2023Curved}. For
$j<k$ write $z-Q_0z=(z-q)-Q_0(z-q)$ with $q\in\poly_j(K)$, and treat each
component of $\nabla z$ in the same way with a polynomial of degree $j-1$.
The estimates then follow from polynomial approximation and the stability
of the projections in $L^2$ and in the $H^1$ seminorm
\cite[Lemmas~2.1 and~2.3]{GuanQueisserZhao2023Curved}.
For $j=1$ the gradient estimate in the $H^1$ seminorm follows
directly from stability applied to $\nabla z\in H^1(K)^2$.
On each edge $e$ of $K$, $d_KQ_hz=Q_bz-\gamma_KQ_0z$ belongs to
$\poly_k(e)$ and is therefore orthogonal to $\gamma_Kz-Q_bz$. Thus
\[
 \nr{\gamma_K(z-Q_0z)}_{\partial K}^2
 =\nr{\gamma_Kz-Q_bz}_{\partial K}^2+\nr{d_KQ_hz}_{\partial K}^2.
\]
The local trace inequality~\cite[Lemma~2.2]{GuanQueisserZhao2023Curved}
then gives~\eqref{eq:approx-edge}.
Testing~\eqref{eq:commutator} with $\bq=\gw Q_hz-\Ph\nabla z$ and using
the inverse trace bound~\cite[Lemma~2.4]{GuanQueisserZhao2023Curved} gives
\[
 \nr{\gw Q_hz-\Ph\nabla z}_K
 \lesssim h_K^{-1/2}\nr{Q_bz-z}_{\partial K}.
\]
This gives~\eqref{eq:approx-cell}. For~\eqref{eq:approx-gradient}
apply~\cite[Lemmas~2.2 and~2.4]{GuanQueisserZhao2023Curved} to
$\nabla z-\Ph\nabla z$ and $\Ph\nabla z-\gw Q_hz$, respectively.
For $j=k$ and the standard weight, \cite[Lemma~2.7]{GuanQueisserZhao2023Curved}
bounds the first and third terms of~\eqref{eq:residual}. With the
present weights, \eqref{eq:approx} and weighted Cauchy--Schwarz bound
the three terms by $C h^j\nr{z}_{H^{j+1}(\Omega)}$ multiplied by
$J_h(v)$, $\nr{\gw v}$ and $s_h(v,v)^{1/2}$, respectively. The second
term also uses the inverse trace bound for $\gw v$.
These factors are controlled by $E_h(v)$, proving~\eqref{eq:residual-bound}.
\end{proof}

\subsection{A shifted Neumann projection}
A shifted Neumann projection avoids time differentiation of the nonlinear
flux. We distinguish two regularity hypotheses for a linear auxiliary
problem. For $F\in L^2(\Omega)$ and $\psi\in H^{1/2}(\Gamma)$ consider
\begin{equation}\label{eq:dual}
 \begin{gathered}
 -D\Delta\phi+\phi=F\quad\text{in }\Omega,\qquad
 D\partial_n\phi=\psi\quad\text{on }\Gamma,\\
 \nr{\phi}_{H^2(\Omega)}\le C\big(\nr{F}+\nr{\psi}_{H^{1/2}(\Gamma)}\big).
 \end{gathered}
\end{equation}
The weak problem has a unique solution in $H^1(\Omega)$ by coercivity
of $(\phi,\xi)+D(\nabla\phi,\nabla\xi)$. The shift removes the need
for a compatibility condition on $F$ and $\psi$.
We call~\eqref{eq:dual} with $\psi=0$ \emph{homogeneous regularity}, and
\eqref{eq:dual} for all $\psi\in H^{1/2}(\Gamma)$ \emph{full regularity}.
Full regularity holds for $C^{1,1}$ boundaries~\cite[Cor.~2.2.2.6]{Grisvard1985}.
Homogeneous regularity also holds on convex
domains~\cite[Thm.~3.2.1.3]{Grisvard1985}.
At a reentrant corner even homogeneous regularity can fail.

For $z\in H^2(\Omega)$ define $P_h z\in V_h$ by
\begin{equation}\label{eq:projection}
 B_h(P_h z,v)=(-D\Delta z+z,v_0)+\ip{D\partial_n z}{v_b}_\Gamma
 \qquad(v\in V_h).
\end{equation}
The mass shift makes $B_h$ positive definite. For the cell and
physical boundary errors of $P_h$ write
$\eta_0=z-(P_h z)_0$ and $\eta_b=\gamma z-(P_h z)_b|_\Gamma$.
We use $H^{-1/2}(\Gamma)$ for the dual of $H^{1/2}(\Gamma)$.

\begin{lemma}[Projection estimates]\label{lem:projection}
For every $z\in H^{k+1}(\Omega)$,
\[
 \en{Q_hz-P_hz}+\nr{\eta_0}+\nr{\eta_b}_\Gamma
 \lesssim h^k\nr{z}_{H^{k+1}(\Omega)} .
\]
If~\eqref{eq:dual} holds, then
\begin{equation}\label{eq:projection-bound}
 \nr{\eta_0}+\nr{\eta_b}_{H^{-1/2}(\Gamma)}
       +h^{1/2}\nr{\eta_b}_\Gamma\ \lesssim\ h^{k+1}\nr{z}_{H^{k+1}(\Omega)}.
\end{equation}
If~\eqref{eq:dual} holds only for $\psi=0$, then~\eqref{eq:projection-bound}
holds with the $H^{-1/2}(\Gamma)$ term omitted.
\end{lemma}
\begin{proof}
Write $\chi=(\chi_0,\chi_b)=Q_h z-P_h z$. Subtracting~\eqref{eq:projection}
from~\eqref{eq:consistency} gives $B_h(\chi,v)=\res(z;v)$ for all $v\in V_h$.
Taking $v=\chi$ and applying Lemma~\ref{lem:approximation} gives
$\en{\chi}\lesssim h^k\nr{z}_{H^{k+1}(\Omega)}$. Since
$\eta_0=z-Q_0z+\chi_0$ and $\eta_b=\gamma z-Q_bz+\chi_b$,
the first estimate follows from~\eqref{eq:approx-cell},
\eqref{eq:approx-edge} and the discrete trace bound
$\nr{\chi_b}_\Gamma\lesssim\en{\chi}$ of Lemma~\ref{lem:wg-trace}.

For the sharper estimates, let $\phi$ solve~\eqref{eq:dual}.
Apply~\eqref{eq:consistency} to $\phi$ with $v=\chi$.
Since $B_h$ is symmetric, $B_h(Q_h\phi,\chi)=\res(z;Q_h\phi)$, and therefore
\[
 \begin{aligned}
 (F,\chi_0)+\ip{\psi}{\chi_b}_\Gamma
 &=B_h(Q_h\phi,\chi)-\res(\phi;\chi)\\
 &=\res(z;Q_h\phi)-\res(\phi;\chi).
 \end{aligned}
\]
We show that $\res(z;Q_h\phi)$ has order $h^{k+1}$ apart from one boundary
term, which cancels below. In its second term the factor $\gw Q_h\phi$ is
not small, so we write
$\gw Q_h\phi=\nabla\phi+(\gw Q_h\phi-\nabla\phi)$. In the part with
$\nabla\phi$, single-valued traces and opposite normals cancel the interior
edges, leaving
\[
 D\sum_K\ip{Q_b z-z}{\nabla\phi\cdot\bn_K}_{\partial K}
          =\ip{\psi}{Q_b z-\gamma z}_\Gamma .
\]
For the part with $\gw Q_h\phi-\nabla\phi$, \eqref{eq:approx} gives
\[
 \left(\sum_K h_K^{-1}\nr{Q_bz-z}_{\partial K}^2\right)^{1/2}
 \left(\sum_K h_K\nr{\gw Q_h\phi-\nabla\phi}_{\partial K}^2\right)^{1/2}
 \lesssim h^{k+1}\nr{z}_{H^{k+1}(\Omega)}\nr\phi_{H^2(\Omega)}.
\]
The first and third terms of~\eqref{eq:residual} are bounded similarly
using factors of orders $h^k$ and $h$ from~\eqref{eq:approx}.
Finally, Lemma~\ref{lem:approximation} with $j=1$ gives
$|\res(\phi;\chi)|\lesssim h\nr\phi_{H^2(\Omega)} E_h(\chi)$.
Since $\eta_b=\gamma z-Q_bz+\chi_b$, adding
$\ip{\psi}{\gamma z-Q_bz}_\Gamma$ cancels the boundary term above.
Adding $(F,z-Q_0z)$ and using~\eqref{eq:approx-cell}
and~\eqref{eq:dual} therefore give
\[
 |(F,\eta_0)+\ip{\psi}{\eta_b}_\Gamma|
   \lesssim h^{k+1}\nr{z}_{H^{k+1}(\Omega)}\big(\nr F+\nr\psi_{H^{1/2}(\Gamma)}\big).
\]
Taking $\psi=0$ and $F=\eta_0$ bounds $\nr{\eta_0}$ and hence
$\nr{\chi_0}\lesssim h^{k+1}\nr{z}_{H^{k+1}(\Omega)}$. Since
$\sum_K\nr{d_K\chi}_{\partial K}^2\le h J_h(\chi)^2$,
\eqref{eq:wg-trace} gives
\[
 \begin{aligned}
 \nr{\chi_b}_\Gamma^2
 &\lesssim\nr{\chi_0}^2+\nr{\chi_0}E_h(\chi)+hE_h(\chi)^2\\
 &\lesssim(h^{2k+2}+h^{2k+1})\nr{z}_{H^{k+1}(\Omega)}^2.
 \end{aligned}
\]
Adding $\nr{\gamma z-Q_b z}_\Gamma$ from~\eqref{eq:approx} proves
the boundary $L^2$ estimate using only homogeneous regularity.
Under full regularity, take $F=0$ and the supremum over
$\nr\psi_{H^{1/2}(\Gamma)}=1$ to obtain the negative norm estimate.
\end{proof}

\subsection{Errors at the time nodes}

\begin{theorem}[Fully discrete errors]\label{thm:imex-error}
Let $u$ solve~\eqref{eq:weak} under Assumption~\ref{ass:data}
and the continuity hypotheses of Section~\ref{sec:imex}. Suppose
$u\in H^1(0,T;H^{k+1}(\Omega))\cap H^2(0,T;L^2(\Omega))$.
Under the mesh condition of Proposition~\ref{prop:local-weight},
use~\eqref{eq:imex} with the weights~\eqref{eq:local-weight} and
$U_h^0=Q_h\uin$. For $e_h^n=Q_hu^n-U_h^n$ we have
\begin{equation}\label{eq:imex-energy}
 \max_{0\le n\le N}\nr{e_0^n}
 +\left(\Delta t\sum_{n=1}^N E_h(e_h^n)^2\right)^{1/2}
 \le C_T(h^k+\Delta t).
\end{equation}
If~\eqref{eq:dual} holds for $\psi=0$, then
\begin{equation}\label{eq:imex-half}
 \max_{0\le n\le N}\nr{u^n-U_0^n}
 +\left(\Delta t\sum_{n=1}^N\nr{\gamma u^n-U_b^n}_\Gamma^2\right)^{1/2}
 \le C_T(h^{k+1/2}+\Delta t).
\end{equation}
\end{theorem}
\begin{proof}
By spatial integration by parts in~\eqref{eq:weak},
$u_t-D\Delta u=f$ and $D\partial_n u=\mathcal G_t(\gamma u)$
hold in $L^2(\Omega)$ and $L^2(\Gamma)$ for a.e.\ $t$, respectively. Here one
first tests in the interior and then uses density of the traces
in $L^2(\Gamma)$. These identities hold at every node by continuity
of $u$ in $H^2(\Omega)$, $u_t$ in $L^2(\Omega)$ and the data as in
Section~\ref{sec:imex}. Define the time residual
\begin{equation}\label{eq:time-residual}
 \mathcal T_n(v)=(\delta_t u^n-u_t(t_n),v_0)
     +\ip{D\partial_n(u^n-u^{n-1})}{v_b}_\Gamma .
\end{equation}
For $I_n=(t_{n-1},t_n)$, the identities
\[
 \delta_tu^n-u_t(t_n)
 =-\frac1{\Delta t}\int_{I_n}(s-t_{n-1})u_{tt}(s)\dd s,
 \qquad
 u^n-u^{n-1}=\int_{I_n}u_t(s)\dd s
\]
and Cauchy--Schwarz give a factor $\sqrt{\Delta t}$ for each term.
The normal trace bound and Lemma~\ref{lem:wg-trace} therefore yield
\[
 |\mathcal T_n(v)|\le d_n\en v,\qquad
 d_n=C\sqrt{\Delta t}\big(\nr{u_{tt}}_{L^2(I_n;L^2(\Omega))}
                 +\nr{u_t}_{L^2(I_n;H^2(\Omega))}\big).
\]
Thus $\Delta t\sum_{n=1}^N d_n^2\le C_T(\Delta t)^2$.
When $\mathcal T_n=0$ we can take $d_n=0$.

\emph{The error equation.}
Set $Z_h^j=P_hu^j$ at every node. Since only the cell component is
differenced in time, we define
\[
 \widehat Z_b^0=Q_bu^0,\quad \widehat Z_b^j=Z_b^j\quad(j\ge1),\qquad
 \xi_h^j=(Z_0^j-U_0^j,\widehat Z_b^j-U_b^j).
\]
Thus $\xi_b^0=0$ and $\xi_0^0=(P_hu^0)_0-Q_0u^0$. Write
$\eta_0^j=u^j-Z_0^j$ and $\eta_b^j=\gamma u^j-Z_b^j$.
By~\eqref{eq:projection} and the differential equation,
\[
 A_h(Z_h^n,v)=(f^n-u_t(t_n)+\eta_0^n,v_0)
              +\ip{D\partial_nu^n}{v_b}_\Gamma .
\]
The mass shift contributes $\eta_0^n$, and
$\delta_t Z_0^n=\delta_t u^n-\delta_t\eta_0^n$.
For the lagged flux we write
$D\partial_nu^{n-1}-\mathcal G_{t_{n-1}}U_b^{n-1}=G^{n-1}+b^n$, where
\[
 G^j=\mathcal G_{t_j}(\gamma u^j)-\mathcal G_{t_j}\widehat Z_b^j,\qquad
 b^n=\mathcal G_{t_{n-1}}\widehat Z_b^{n-1}
         -\mathcal G_{t_{n-1}}U_b^{n-1}.
\]
Adding the time difference to the projection identity and
subtracting~\eqref{eq:imex}, we obtain
\begin{align*}
 (\delta_t\xi_0^n,v_0)+A_h(\xi_h^n,v)
 &=\ip{b^n}{v_b}_\Gamma+\mathcal T_n(v)\\
 &\quad+(\eta_0^n-\delta_t\eta_0^n,v_0)+\ip{G^{n-1}}{v_b}_\Gamma .
\end{align*}
This has the form~\eqref{eq:imex-stability-equation} with
$\nr{b^n}_\Gamma\le L\nr{\xi_b^{n-1}}_\Gamma$ by Lipschitz continuity.

\emph{A common estimate.}
Let $m$ denote the order of the cell estimate in Lemma~\ref{lem:projection}.
We can always take $m=k$. Under homogeneous regularity in~\eqref{eq:dual}
we can also take $m=k+1$.
On each mesh $P_h:H^2(\Omega)\to V_h$ is bounded and linear, so
\[
 \delta_t\eta_0^n=\bar u_t^n-(P_h\bar u_t^n)_0,\qquad
 \bar u_t^n=\frac1{\Delta t}\int_{I_n}u_t(s)\dd s .
\]
Jensen's inequality gives
$\Delta t\sum_{n=1}^N\nr{\bar u_t^n}_{H^{k+1}(\Omega)}^2
\le\nr{u_t}_{L^2(0,T;H^{k+1}(\Omega))}^2$.
The nodal norms are uniformly bounded since $u\in C([0,T];H^{k+1}(\Omega))$.
Applying Lemma~\ref{lem:projection} to $u^n$ and $\bar u_t^n$, we use
$\xi_0^0=(u^0-Q_0u^0)-\eta_0^0$ and~\eqref{eq:approx-cell} to obtain
\[
 \nr{\xi_0^0}^2+\max_n\nr{\eta_0^n}^2
       +\Delta t\sum_{n=1}^N\nr{\delta_t\eta_0^n}^2\le C_T h^{2m}.
\]
Since $X(\xi_h^0)=\nr{\xi_0^0}^2$, Theorem~\ref{thm:imex-stability} with
\[
 r_n=d_n+\nr{\eta_0^n}+\nr{\delta_t\eta_0^n}
   +\sup_{v\ne0}\frac{|\ip{G^{n-1}}{v_b}_\Gamma|}{\en v}
\]
yields
\begin{equation}\label{eq:comparison}
 \max_n\nr{\xi_0^n}
 +\left(\Delta t\sum_{n=1}^N\en{\xi_h^n}^2\right)^{1/2}
 \le C_T\left(h^m+\Delta t+
   \max_{0\le j<N}\sup_{v\ne0}
   \frac{|\ip{G^j}{v_b}_\Gamma|}{\en v}\right).
\end{equation}
By Lemma~\ref{lem:wg-trace} the supremum is bounded by
$C\nr{G^j}_\Gamma$. Lipschitz continuity and~\eqref{eq:approx-edge} give
\[
 \nr{G^0}_\Gamma\le L\nr{\gamma u^0-Q_bu^0}_\Gamma\lesssim h^{k+1/2},
 \qquad
 \nr{G^j}_\Gamma\le L\nr{\eta_b^j}_\Gamma\quad(j\ge1).
\]

\emph{Energy error.}
Take $m=k$. The first estimate in Lemma~\ref{lem:projection} gives
$\nr{\eta_b^j}_\Gamma\lesssim h^k$, so~\eqref{eq:comparison} bounds
the error relative to $P_hu^n$ by $C_T(h^k+\Delta t)$. Since $e_h^0=0$ and
\[
 e_h^n=(Q_hu^n-P_hu^n)+\xi_h^n\qquad(n\ge1),
\]
the bound on $\en{Q_hu^n-P_hu^n}$ in the same lemma gives~\eqref{eq:imex-energy}.

\emph{Bulk and boundary errors.}
Under homogeneous regularity, take $m=k+1$. Lemma~\ref{lem:projection}
now gives $\nr{\eta_b^j}_\Gamma\lesssim h^{k+1/2}$. Hence the right side
of~\eqref{eq:comparison} is bounded by $C_T(h^{k+1/2}+\Delta t)$. We have
\[
 u^n-U_0^n=\eta_0^n+\xi_0^n\quad(n\ge0),\qquad
 \gamma u^n-U_b^n=\eta_b^n+\xi_b^n\quad(n\ge1).
\]
Combining these identities with the projection estimates and
$\nr{\xi_b^n}_\Gamma\lesssim\en{\xi_h^n}$ proves~\eqref{eq:imex-half}.
\end{proof}

The $\Delta t$ term in both estimates can be omitted when
\eqref{eq:time-residual} vanishes at every step.

\subsection{Optimal bulk convergence for a smoother flux}\label{sec:optimal}

The proof of Theorem~\ref{thm:imex-error} bounds $G^j$ in
$L^2(\Gamma)$. To gain the remaining half order in the bulk, we
estimate its pairing with $v_b$ in~\eqref{eq:comparison} directly.

\begin{theorem}[Optimal bulk error]\label{thm:optimal}
In Theorem~\ref{thm:imex-error} assume~\eqref{eq:dual} for all
$\psi\in H^{1/2}(\Gamma)$. At $s=(\gamma u)(x,t)$ suppose a
measurable $a=a(x,t)$ satisfies
\begin{align}
 |g(x,t,r)-g(x,t,s)-a(x,t)(r-s)|
    &\le C|r-s|^{3/2}\qquad(r\in\R),\label{eq:expansion}\\
 \nr{a(\cdot,t)\zeta}_{H^{1/2}(\Gamma)}
    &\le C\nr\zeta_{H^{1/2}(\Gamma)}
       \qquad(\zeta\in H^{1/2}(\Gamma))\label{eq:multiplier}
\end{align}
for a.e.\ $(x,t)$ and a.e.\ $t$, respectively, with uniform constants.
Then
\begin{equation}\label{eq:imex-full}
 \max_{0\le n\le N}\nr{u^n-U_0^n}\le C_T(h^{k+1}+\Delta t).
\end{equation}
\end{theorem}

\begin{proof}
By~\eqref{eq:comparison} with $m=k+1$ it suffices to show
$|\ip{G^j}{v_b}_\Gamma|\lesssim h^{k+1}\en v$ for $0\le j<N$. We first bound
the boundary error in a negative norm. We then replace $v_b$ by the trace
of an $H^1(\Omega)$ function and estimate the pairing.

\emph{The boundary error.}
In $G^j$ the comparison trace is $Q_bu^0$ at $j=0$ and
$(P_hu^j)_b$ for $j\ge1$. For either boundary function
$r=Q_bu$ or $r=(P_hu)_b$, put $\varepsilon_b=\gamma u-r$ on $\Gamma$.
Uniformly in time,
\[
 \nr{\varepsilon_b}_{H^{-1/2}(\Gamma)}+h^{1/2}\nr{\varepsilon_b}_\Gamma
 \lesssim h^{k+1}.
\]
For $r=(P_hu)_b$ this is Lemma~\ref{lem:projection}. For $r=Q_bu$,
apply~\eqref{eq:approx-edge} and use orthogonality to the edge means
$\zeta_e$ of $\zeta\in H^{1/2}(\Gamma)$. Indeed,
\[
 \sum_{e\subset\Gamma}\nr{\zeta-\zeta_e}_e^2
 =\sum_{e\subset\Gamma}\frac1{2|e|}\int_e\int_e|\zeta(x)-\zeta(y)|^2\dd S_x\dd S_y
 \lesssim h\nr\zeta_{H^{1/2}(\Gamma)}^2
\]
by $\operatorname{diam}(e)^2\le h|e|$.
Orthogonality gives
$\ip{\varepsilon_b}{\zeta}_\Gamma=\sum_e\ip{\varepsilon_b}{\zeta-\zeta_e}_e$,
so Cauchy--Schwarz bounds this pairing by
$C h^{1/2}\nr{\varepsilon_b}_\Gamma\nr\zeta_{H^{1/2}(\Gamma)}
\lesssim h^{k+1}\nr\zeta_{H^{1/2}(\Gamma)}$.

\emph{A conforming test.}
The $H^{-1/2}(\Gamma)$ bound on $\varepsilon_b$ can be paired only with functions
in $H^{1/2}(\Gamma)$, but $v_b$ may jump between edges. We therefore
approximate $v_b$ on $\Gamma$ by the trace of a function in $H^1(\Omega)$.
For $v\in V_h$ define $w\in H^1(\Omega)$ by
\[
 (w,\xi)+D(\nabla w,\nabla\xi)=(v_0,\xi)+D(\gw v,\nabla\xi)
 \qquad(\xi\in H^1(\Omega)).
\]
Then $\nr w_{H^1(\Omega)}\lesssim\en v$. Testing with the homogeneous Neumann
solution of $-D\Delta\phi+\phi=w-v_0$ and integrating cellwise gives
\[
 \begin{aligned}
 \nr{w-v_0}^2
 &=D(\gw v-\nabla_hv_0,\nabla\phi)
       +D\sum_K\ip{v_0}{\nabla\phi\cdot\bn_K}_{\partial K}\\
 &=-D\sum_K\ip{d_Kv}{(\nabla\phi-\Ph\nabla\phi)\cdot\bn_K}_{\partial K}\\
 &\lesssim h J_h(v)\nr\phi_{H^2(\Omega)} .
 \end{aligned}
\]
For the second line, $\gw v$ and $\nabla_hv_0$ lie in $[\poly_{k-1}(K)]^2$ on
each cell, so $\nabla\phi$ may be replaced by $\Ph\nabla\phi$ in the first
term, and~\eqref{eq:weak-gradient} gives
$(\gw v-\nabla v_0,\Ph\nabla\phi)_K=\ip{d_Kv}{\Ph\nabla\phi\cdot\bn_K}_{\partial K}$.
In the second term write $v_0=v_b-d_Kv$. The part with $v_b$ cancels on
interior edges and is zero on $\Gamma$ because $\partial_n\phi=0$.
The last line follows from
\eqref{eq:approx-gradient} with $j=1$ and weighted Cauchy--Schwarz.
Since $\nr\phi_{H^2(\Omega)}\lesssim\nr{w-v_0}$, the function $p=v_0-w$
satisfies $\nr p\lesssim h\en v$. The cell-gradient estimate in the proof of
Lemma~\ref{lem:wg-trace} and the bound on $w$ give
$\nr{\nabla_h p}\le\nr{\nabla_hv_0}+\nr{\nabla w}\lesssim\en v$. The local trace inequality
\cite[Lemma~2.2]{GuanQueisserZhao2023Curved} yields
$\sum_K h_K\nr p_{\partial K}^2\lesssim h^2\en v^2$.

By density, \eqref{eq:trace-identity} also holds for cell functions in $H^1(K)$
and single-valued edge values in $L^2(e)$. Apply it with cell component
$p=v_0-w$ and edge component $v_b-w$. Subtracting the same trace of $w$ from
both components leaves the mismatch $d_Kv$ unchanged.
Bounding the volume and edge terms as in Lemma~\ref{lem:wg-trace} gives
\[
 \begin{aligned}
 \nr{v_b-\gamma w}_\Gamma^2
 &\lesssim\nr p^2+\nr p\nr{\nabla_hp}
       +\left(\sum_K h_K\nr p_{\partial K}^2\right)^{1/2}J_h(v)
       +hJ_h(v)^2\\
 &\lesssim h\en v^2.
 \end{aligned}
\]
Taking square roots yields
$\nr{v_b-\gamma w}_\Gamma\lesssim h^{1/2}\en v$.

\emph{The flux pairing.}
With $G=\mathcal G_t(\gamma u)-\mathcal G_t r$, split
\[
 \ip G{v_b}_\Gamma=\ip G{v_b-\gamma w}_\Gamma+
 \ip{\varepsilon_b}{a\gamma w}_\Gamma+\ip{G-a\varepsilon_b}{\gamma w}_\Gamma .
\]
Lipschitz continuity, the boundary estimates above and
\eqref{eq:multiplier} give
\[
 \begin{aligned}
 |\ip G{v_b-\gamma w}_\Gamma|
 &\le L\nr{\varepsilon_b}_\Gamma\nr{v_b-\gamma w}_\Gamma
   \lesssim h^{k+1}\en v,\\
 |\ip{\varepsilon_b}{a\gamma w}_\Gamma|
 &\le\nr{\varepsilon_b}_{H^{-1/2}(\Gamma)}
       \nr{a\gamma w}_{H^{1/2}(\Gamma)}
   \lesssim h^{k+1}\en v.
 \end{aligned}
\]
Use $H^{1/2}(\Gamma)\hookrightarrow L^4(\Gamma)$
\cite[Thm.~6.10]{DiNezzaPalatucciValdinoci2012} in local charts.
By~\eqref{eq:expansion} with $s=\gamma u$,
$|G-a\varepsilon_b|\le C|\varepsilon_b|^{3/2}$. H\"older's inequality with exponents $4/3$
and $4$ gives
\[
 |\ip{G-a\varepsilon_b}{\gamma w}_\Gamma|
 \lesssim\nr{\varepsilon_b}_\Gamma^{3/2}\nr{\gamma w}_{L^4(\Gamma)}
 \lesssim h^{(3/2)(k+1/2)}\en v\lesssim h^{k+1}\en v .
\]
For each choice of $r$, these estimates give
$|\ip G{v_b}_\Gamma|\lesssim h^{k+1}\en v$ for a.e.\ $t$.
Continuity of the pairing extends the bound to every node.
In~\eqref{eq:comparison} we use $r=Q_bu$ at $t_0$ and $r=(P_hu)_b$
at later nodes to estimate $G^j$. The cell comparison remains
$Z_0^j=(P_hu^j)_0$ even at $t_0$. Adding $\nr{\eta_0^n}$ proves~\eqref{eq:imex-full}.
\end{proof}

\section{Numerical experiments on the disk}\label{sec:numerics}

We first test whether time refinement can amplify errors starting
from exact initial values. We then examine the spectrum and the
evolution of a perturbation on one arc. Finally, we measure the
spatial rates for a smooth flux.

\subsection{Meshes and error measures}

\begin{figure}[htp]
\centering
\includegraphics[width=.95\linewidth]{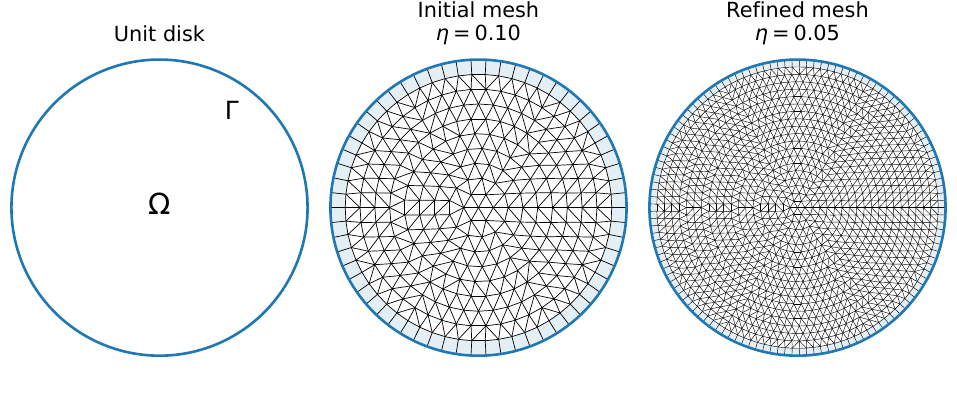}
\caption{Unit disk with the Robin condition on the entire circle
(left), initial mesh (middle) and first refinement (right).
The shaded layer contains 62 and 125 curved cells, respectively.}
\label{fig:disk-mesh}
\end{figure}

Let $\Omega=\{(x,y):x^2+y^2<1\}$. We use the fitted boundary layer
from~\cite[Sec.~5]{GuanZhao2026Coupled} and apply WG on
\emph{every} cell. For a layer of thickness $\eta$, place
$m=\lfloor 2\pi/\eta\rfloor$ equally spaced vertices on the circle
of radius $1-\eta$. Form a Delaunay triangulation of the enclosed polygon
using points on concentric rings. Join each polygon vertex to the corresponding
point on the unit circle by a radial segment. Each boundary cell
then has three straight sides and one circular arc
(Figure~\ref{fig:disk-mesh}).

As in~\cite[Sec.~5]{GuanQueisserZhao2023Curved},
we choose independent polynomial traces on each arc. Let $\alpha=\pi/m$
and let $\varphi\in[-\alpha,\alpha]$ measure the angle from the arc
midpoint. For linear ($P_1$) and quadratic ($P_2$) elements we use
\[
 \xi=\frac{\sin\varphi}{\sin\alpha},\qquad
 \zeta=\left(\frac{\sin(\varphi/2)}{\sin(\alpha/2)}\right)^2,
 \qquad
 \begin{array}{ll}
 P_1\colon & 1,\ \xi,\ \zeta,\\
 P_2\colon & 1,\ \xi,\ \zeta,\ \xi\zeta,\ \zeta^2 .
 \end{array}
\]
In coordinates $(X,Y)=(\cos\varphi,\sin\varphi)$ obtained by rotating
the physical axes, $\xi=Y/\sin\alpha$ and
$\zeta=(1-X)/(1-\cos\alpha)$. Thus the $P_1$ basis spans the same
space as $1,x,y$. On short arcs, $Y=O(\alpha)$ and
$1-X=O(\alpha^2)$; scaling these variations to order one improves
conditioning. The circle equation makes $\xi^2$ redundant for $P_2$,
leaving five independent quadratic traces. A straight edge needs only
two or three basis functions, respectively.

We use ten-point Gauss--Legendre rules in each parameter coordinate.
On triangles we use the two-dimensional Duffy transformation described
by Lyness and Cools~\cite[Sec.~2.1]{LynessCools1994}.
For a boundary cell $K$ whose circular arc has endpoint angles
$\vartheta_0<\vartheta_1$, the chord-to-arc map is, for $s,t\in[0,1]$,
\[
 \begin{aligned}
 \vartheta(s)&=(1-s)\vartheta_0+s\vartheta_1,
 &\mathbf r(s)&=(\cos\vartheta(s),\sin\vartheta(s)),\\
 \mathbf c(s)&=(1-\eta)\big((1-s)\mathbf r(0)+s\mathbf r(1)\big),
 &\Phi_K(s,t)&=(1-t)\mathbf c(s)+t\mathbf r(s).
 \end{aligned}
\]
Here $t=0$ gives the inner chord, $t=1$ the circular arc, and
$s=0,1$ the radial sides. The cell quadrature weights include
$|\det(\partial_s\Phi_K,\partial_t\Phi_K)|$.
Both maps are used only for integration; the polynomial bases remain
in physical coordinates.

We use $D=0.7$ and the time discretization in~\eqref{eq:imex}. The Robin condition
is imposed on the entire unit circle in every example. For each prescribed
solution $u$ we take $f=u_t-D\Delta u$, $\uin=u(\cdot,0)$ and
$U_h^0=Q_h\uin$. For the manufactured tests, the smooth nonlinear flux is
\begin{equation}\label{eq:test-flux}
 g(\cdot,t,s)=D\partial_n u(\cdot,t)
       +L\big[\tanh(\gamma u(\cdot,t))-\tanh s\big].
\end{equation}
The bracket vanishes at the exact trace. In the nodal rule we use
$t=t_{n-1}$ throughout~\eqref{eq:test-flux} and set $s=U_b^{n-1}$.
Examples~\ref{ex:projected} and~\ref{ex:smooth} share this flux form,
with their respective prescribed solutions and values of $L$.
Example~\ref{ex:disk-spectrum} uses $g(s)=-10s$, and
Example~\ref{ex:perturbation} uses $g(s)=-10\tanh s$.

With $u^n=u(t_n)$, the cell error is $e_\Omega=\max_{0\le n\le N}\nr{u^n-U_0^n}$.
For the energy and boundary errors of Theorem~\ref{thm:imex-error} we use
\begin{equation}\label{eq:test-errors}
 e_E=\left(\Delta t\sum_{n=1}^N E_h(Q_hu^n-U_h^n)^2\right)^{1/2},
 \qquad
 e_\Gamma=\left(\Delta t\sum_{n=1}^N
                    \nr{\gamma u^n-U_b^n}_\Gamma^2\right)^{1/2}.
\end{equation}
Only the energy error $e_E$ in~\eqref{eq:test-errors} uses the WG projection. For
successive values $z_1>z_2$ of $h$ or $\Delta t$, the observed rate
is $\log(e_1/e_2)/\log(z_1/z_2)$, computed before rounding.

\subsection{Time refinement and the boundary weight}\label{sec:disk-stability}

We now fix $k=1$ and $L=10$. The four cases in the following tables
and figures specify both the mesh parameter $\eta$ and the stabilization
weights. Every case uses $\tau_{K,e}=h_K^{-1}$ on interior edges.
The boundary weights and their minimum $\tau_\Gamma$, defined
in~\eqref{eq:tau-gamma}, are
\[
 \begin{array}{lccc}
 \text{Case} & \eta & \tau_{K,e}\ (e\subset\Gamma) & \tau_\Gamma\\[2pt]
 \text{Standard} & 0.10 & h_K^{-1} & 7.2103<L\\
 \text{Equality} & 0.10 & \max\{h_K^{-1},L\} & L=10\\
 \text{Boundary} & 0.10 & \max\{h_K^{-1},2L\} & 2L=20\\
 \text{Refined} & 0.05 & h_K^{-1} & 14.2860>L
 \end{array}
\]
For the linear flux $g(s)=-Ls$, Theorem~\ref{thm:imex-mode} predicts
unbounded amplification under time refinement for \emph{Standard}.
\emph{Equality} is the threshold case: its modal amplification over a
fixed time interval stays bounded (Remark~\ref{rem:fixed-time-growth}),
but the energy estimate~\eqref{eq:imex-fixed-stability} cannot hold
uniformly in the number of steps (Corollary~\ref{cor:imex-threshold}).
\emph{Boundary} implements
\eqref{eq:local-weight} with $\theta=1/2$, so Proposition~\ref{prop:local-weight}
and Theorem~\ref{thm:imex-stability} apply. \emph{Refined} moves
$\tau_\Gamma$ above $L$ by mesh refinement while keeping the standard
weight formula, satisfying the fixed-mesh stability condition of
Corollary~\ref{cor:imex-threshold}.

\begin{example}[Time refinement with smooth initial data]\label{ex:projected}
Use the smooth flux~\eqref{eq:test-flux} with $L=10$ and set
\[
  u(x,y,t)=0.01e^t(1+0.2x-0.3y),\qquad f=u,\qquad T=0.01 .
\]
The trace stays near zero, where the flux slope is close to $-10$.
The discrete spaces reproduce $u$ and its traces exactly. We start
from $Q_hu(0)$ without an added perturbation. Time differencing
and lagging the flux introduce errors at each step.

\begin{table}[!htbp]
\centering
\caption{Example~\ref{ex:projected}. Boundary error $e_\Gamma$ with
exact initial values. The last column gives the rate for the
\emph{Boundary} case.}
\label{tab:disk-projected}
\smallskip
\small
\setlength{\tabcolsep}{3pt}
\begin{tabular*}{\linewidth}{@{\extracolsep{\fill}}rrrrrr@{}}
\toprule
$N$ & Standard & Equality & Boundary & Refined & Boundary rate \\
\midrule
10 & $3.07\times 10^{-8}$ & $2.65\times 10^{-8}$ & $2.54\times 10^{-8}$ & $2.46\times 10^{-8}$ & -- \\
20 & $1.28\times 10^{-7}$ & $1.26\times 10^{-8}$ & $1.22\times 10^{-8}$ & $1.18\times 10^{-8}$ & 1.05 \\
40 & $3.14\times 10^{-5}$ & $6.17\times 10^{-9}$ & $6.01\times 10^{-9}$ & $5.80\times 10^{-9}$ & 1.03 \\
80 & $9.34\times 10^{-2}$ & $3.05\times 10^{-9}$ & $2.98\times 10^{-9}$ & $2.87\times 10^{-9}$ & 1.01 \\
160 & $1.65\times 10^{-1}$ & $1.52\times 10^{-9}$ & $1.48\times 10^{-9}$ & $1.43\times 10^{-9}$ & 1.01 \\
320 & $1.92\times 10^{-1}$ & $7.56\times 10^{-10}$ & $7.40\times 10^{-10}$ & $7.14\times 10^{-10}$ & 1.00 \\
640 & $2.04\times 10^{-1}$ & $3.78\times 10^{-10}$ & $3.70\times 10^{-10}$ & $3.56\times 10^{-10}$ & 1.00 \\
\bottomrule
\end{tabular*}%
\end{table}

In Table~\ref{tab:disk-projected}, increasing $N$ from 10 to 640
raises $e_\Gamma$ from $3.07\times10^{-8}$ to $0.204$ on the initial
mesh with standard weights. Changing only the boundary weight brings
the error down to $3.70\times10^{-10}$ and restores first-order
convergence. One mesh refinement has a similar effect.
For Standard, Equality and Boundary at $N=80$ and $640$, solving
all $3642$ equations without cell elimination changed the cell and
boundary errors by less than $2\times10^{-8}$ in relative terms.

The equality case is accurate for these particular data. Replacing
$\tanh$ by the identity in~\eqref{eq:test-flux} gives a flux of slope
$-10$ and reproduces every entry in the Equality column of
Table~\ref{tab:disk-projected} to the digits shown. For this linear
flux at $\tau_\Gamma=L$, Theorem~\ref{thm:imex-mode} gives
$\lambda_{\min}<-1$. The explicit bound in
Remark~\ref{rem:fixed-time-growth} shows that the amplification factor
$|\lambda_{\min}|^N$ stays bounded for fixed $T=N\Delta t$.
The boundary perturbation in Example~\ref{ex:perturbation}
illustrates the loss of uniform control of the accumulated energy
in Corollary~\ref{cor:imex-threshold}.
\end{example}

\begin{example}[Decay of the linear modes]
\label{ex:disk-spectrum}
Take $f=0$ and $g(s)=-10s$. To compute $\lambda_{\min}$, write
$\lambda_{\min}=-a$. By~\eqref{eq:imex-rayleigh}, $a$ is the smallest
positive value for which the form
\[
 (1+a)\nr{v_0}^2+\Delta t\big(a E_h(v)^2-L\nr{v_b}_\Gamma^2\big)
\]
is positive semidefinite. We eliminate the cell and interior edge
variables and locate the zero of the smallest eigenvalue of the
remaining boundary matrix. Setting $a=1$ and varying $\Delta t$
similarly gives the critical step size $\Delta t_*$
in~\eqref{eq:critical-step} when $\tau_\Gamma>L$.

\begin{table}[!htbp]
\centering
\caption{Example~\ref{ex:disk-spectrum}. Smallest eigenvalue at three
step sizes, its predicted limit and the step size $\Delta t_*$ at which
it crosses $-1$. The entry
\emph{none} means that no positive step gives strict decay of every mode.}
\label{tab:disk-spectrum}
\smallskip
\small
\setlength{\tabcolsep}{3pt}
\begin{tabular*}{\linewidth}{@{\extracolsep{\fill}}lrrrrrr@{}}
\toprule
Case & $\tau_\Gamma$ & $\Delta t=10^{-1}$ & $10^{-2}$ & $10^{-5}$ & $-L/\tau_\Gamma$ & $\Delta t_*$ \\
\midrule
Standard & 7.2103 & $-3.95246$ & $-1.60735$ & $-1.38714$ & $-1.38691$ & none \\
Equality & 10.0000 & $-3.94079$ & $-1.21591$ & $-1.00034$ & $-1.00000$ & none \\
Boundary & 20.0000 & $-3.92525$ & $-1.02827$ & $-0.50032$ & $-0.50000$ & 0.0094707 \\
Refined & 14.2860 & $-3.88192$ & $-0.95287$ & $-0.70079$ & $-0.69998$ & 0.0109481 \\
\bottomrule
\end{tabular*}%
\end{table}
\FloatBarrier

For the \emph{Boundary} case in Table~\ref{tab:disk-spectrum},
Theorem~\ref{thm:imex-stability}, applied as in Remark~\ref{rem:imex-application},
gives a finite-time energy bound for every step size. The smallest eigenvalue is $-1.02827$ at $\Delta t=0.01$
and tends to $-0.5$ as $\Delta t\to0$. All modes decay precisely
when $\Delta t<\Delta t_*\approx0.0094707$, by
Remark~\ref{rem:critical-step}.
\end{example}

\begin{example}[Perturbing one boundary arc]
\label{ex:perturbation}
Set $T=0.01$, $f=0$ and $g(s)=-10\tanh s$.
On one boundary arc $e$ choose $b\in\poly_1(e)$ with
$\nr b_e=1$ and $\int_e b\,\bn\dd S=0$. Extend $b$ by zero to
the other edges and set $U_h^0=(0,\varepsilon b)$ with
$\varepsilon=10^{-8}$. By~\eqref{eq:weak-gradient},
$\gw(0,b)=0$, as in the proof of Theorem~\ref{thm:imex-mode}.
Remark~\ref{rem:nonlinear-flux} describes the linearized update
near zero for this flux.

\begin{figure}[htp]
\centering
\includegraphics[width=.90\linewidth]{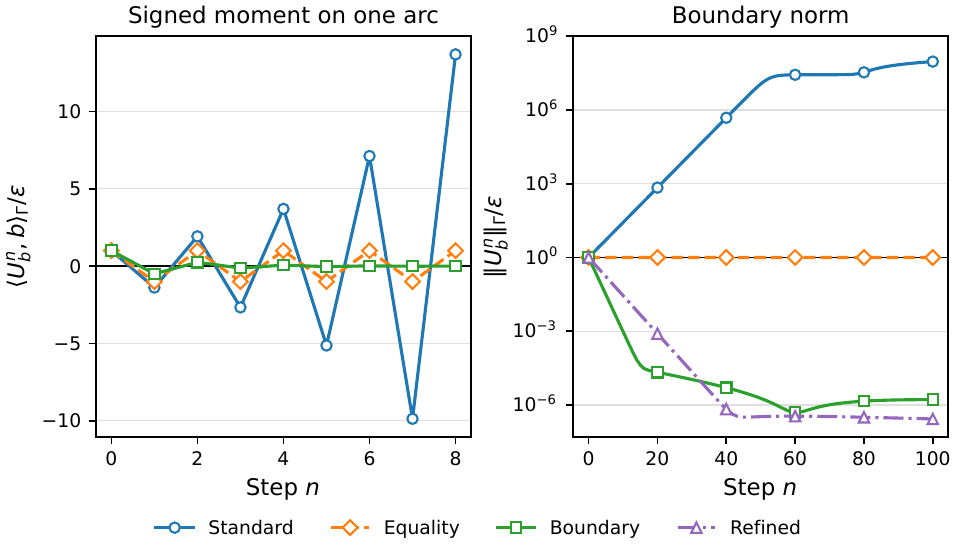}
\caption{Example~\ref{ex:perturbation}. Alternating sign on one arc
for Standard, Equality and Boundary (left). Relative boundary norm
over 100 steps for all four cases (right). Refined is shown only in
the right panel.}
\label{fig:perturbation}
\end{figure}

With standard weights on the initial mesh, the boundary norm increases
by nearly eight orders of magnitude in 100 steps, from $10^{-8}$ to
$0.925$ (Figure~\ref{fig:perturbation}). The saturation of $\tanh$ limits
growth; with the linear flux $g(s)=-10s$, the boundary norm instead
reaches $1.60\times10^6$.
Raising only the boundary weight to 20 reduces the final norm to
$1.66\times10^{-14}$, and one refinement with standard weights reduces
it to $2.71\times10^{-15}$.

At equality the trace norm stays near its initial value.
Following the distinction in Remark~\ref{rem:fixed-time-growth},
we compare the endpoint and accumulated energy in~\eqref{eq:imex-fixed-stability}. Set
\[
 X_n=X(U_h^n),\qquad
 R_N=\frac{\Delta t}{X_0}\sum_{n=1}^N\en{U_h^n}^2,
 \qquad X_0=\Delta t\,L\varepsilon^2 .
\]
With $T$ and $\varepsilon$ fixed, $X_0$ decreases in proportion to
$\Delta t$ as $N$ increases. Thus growth of $R_N$ indicates loss of
uniform control relative to $X_0$; it does not by itself imply
divergence of the unnormalized energy sum.
As $N$ increases from $10$ to $320$, Equality gives $X_N/X_0\approx
1.0002$ throughout while $R_N$ increases from $10.00$ to $320.03$.
With the boundary weight $2L$, $R_N$ stays near $2/3$.
\end{example}
\FloatBarrier

\subsection{Accuracy for linear and quadratic elements}\label{sec:disk-rates}

We halve $\eta$ from $0.1$ to $0.00625$. The maximum diameter $h$
decreases from $0.14235$ to $0.00890$, and neighboring diameters
differ by a factor below $1.42$. We use~\eqref{eq:local-weight}
with $\theta=1/2$.

\begin{example}[Spatial refinement with a smooth flux]\label{ex:smooth}
Set $T=1$, $N=16$, $L=1$ and use~\eqref{eq:test-flux}. In this case
$h_K^{-1}>2L$ on every mesh, so the weights are standard. Choose
\begin{equation}\label{eq:test-space}
 \begin{aligned}
 u(x,y,t)&=1+0.4\sin(2x+y)+0.3\cos(x-2y)+t\,w(x,y),\\
 w(x,y)&=1+\tfrac14(1-x^2-y^2)^2 .
 \end{aligned}
\end{equation}
This choice separates spatial error from time consistency error.
The backward difference is exact because $u$ is affine in time.
Although the trace changes with time, $\partial_n w=0$ on the circle,
so the flux at the old exact trace equals the current normal flux.
Thus $\mathcal T_n=0$ in~\eqref{eq:time-residual} for every step.

\begin{table}[!htbp]
\centering
\caption{Example~\ref{ex:smooth}. Spatial errors for the smooth flux.
The three columns for each degree give $e_\Omega$, $e_E$ and
$e_\Gamma$, with rates in parentheses.}
\label{tab:disk-smooth}
\smallskip
\begingroup\footnotesize\setlength{\tabcolsep}{1.5pt}%
\renewcommand{\arraystretch}{1.13}%
\begin{tabular*}{\linewidth}{@{\extracolsep{\fill}}r*{6}{r@{\,}l}@{}}
\toprule
& \multicolumn{6}{c}{$P_1$ elements} & \multicolumn{6}{c}{$P_2$ elements}\\
\cmidrule(lr){2-7}\cmidrule(lr){8-13}
$h$ & \multicolumn{2}{c}{Cell} & \multicolumn{2}{c}{Energy} & \multicolumn{2}{c}{Boundary} & \multicolumn{2}{c}{Cell} & \multicolumn{2}{c}{Energy} & \multicolumn{2}{c}{Boundary} \\
\midrule
0.14235 & $8.27{\times}10^{-3}$ & (--) & $1.15{\times}10^{-1}$ & (--) & $4.99{\times}10^{-3}$ & (--) & $3.09{\times}10^{-4}$ & (--) & $5.94{\times}10^{-3}$ & (--) & $1.80{\times}10^{-4}$ & (--) \\
0.07117 & $1.82{\times}10^{-3}$ & (2.19) & $5.40{\times}10^{-2}$ & (1.09) & $1.17{\times}10^{-3}$ & (2.09) & $3.38{\times}10^{-5}$ & (3.19) & $1.37{\times}10^{-3}$ & (2.12) & $2.36{\times}10^{-5}$ & (2.93) \\
0.03559 & $4.04{\times}10^{-4}$ & (2.17) & $2.59{\times}10^{-2}$ & (1.06) & $2.82{\times}10^{-4}$ & (2.05) & $3.85{\times}10^{-6}$ & (3.13) & $3.25{\times}10^{-4}$ & (2.07) & $3.03{\times}10^{-6}$ & (2.96) \\
0.01779 & $9.28{\times}10^{-5}$ & (2.12) & $1.27{\times}10^{-2}$ & (1.03) & $6.93{\times}10^{-5}$ & (2.02) & $4.55{\times}10^{-7}$ & (3.08) & $7.91{\times}10^{-5}$ & (2.04) & $3.86{\times}10^{-7}$ & (2.97) \\
0.00890 & $2.20{\times}10^{-5}$ & (2.07) & $6.25{\times}10^{-3}$ & (1.02) & $1.72{\times}10^{-5}$ & (2.01) & $5.52{\times}10^{-8}$ & (3.05) & $1.95{\times}10^{-5}$ & (2.02) & $4.87{\times}10^{-8}$ & (2.99) \\
\bottomrule
\end{tabular*}\endgroup
\end{table}

Table~\ref{tab:disk-smooth} shows rates close to $k$ in energy and
$k+1$ in the cell norm, in agreement with the spatial orders
in~\eqref{eq:imex-energy} and~\eqref{eq:imex-full}. The bounded,
Lipschitz derivative of $\tanh$ gives~\eqref{eq:expansion}, and
$-L/\cosh^2(\gamma u)$ is a smooth multiplier on the circle. The boundary rates also approach $k+1$,
which exceeds the order $k+1/2$ in~\eqref{eq:imex-half}.
\end{example}

\section{Conclusions}\label{sec:conclusions}

An explicit Robin flux can make the WG scheme unstable at every step
size, because the edge unknowns have no time derivative. For $k=1$ and
$g(s)=-Ls$ with $\tau_\Gamma<L$, the growth over a fixed time interval
becomes unbounded as $\Delta t\to0$. At $\tau_\Gamma=L$, the
smallest-eigenvalue mode has bounded amplification over a fixed time
interval, but the accumulated energy estimate relative to $X(e_h^0)$
is not uniform in the number of steps. For any polynomial degree, the
sharp condition for energy stability on a fixed mesh is $\mu_h>L$
(Corollary~\ref{cor:imex-threshold}). For higher degrees, $\mu_h$ can depend on the boundary
geometry, as shown in Remark~\ref{rem:boundary-geometry}.

On meshes with comparable neighboring cell diameters, the boundary
weights~\eqref{eq:local-weight} give a finite-time energy bound uniform
in $h$ and $\Delta t$, without a time-step restriction. For $g(s)=-Ls$,
decay of every mode still requires $\Delta t<\Delta t_*$.
For smooth solutions the time-integrated energy error is $O(h^k+\Delta t)$.
Under homogeneous elliptic regularity, the bulk and time-integrated boundary
$L^2$ errors are $O(h^{k+1/2}+\Delta t)$. The bulk error improves to
$O(h^{k+1}+\Delta t)$ under the assumptions of Theorem~\ref{thm:optimal}.

The numerical experiments on the unit disk confirm the predicted
instability and show first-order convergence in time with the modified
boundary weights. Whether global Lipschitz continuity of the flux suffices
for the optimal bulk rate under full elliptic regularity remains open.

\section*{Acknowledgments}

The numerical computations used Delta at the National Center for
Supercomputing Applications (NCSA) through allocation MTH250036 from
the Advanced Cyberinfrastructure Coordination Ecosystem: Services \&
Support (ACCESS) program~\cite{BoernerEtAl2023ACCESS}.
ACCESS is supported by NSF Grants Nos.~2138259, 2138286, 2138307,
2137603 and 2138296. Delta is supported by NSF Award OAC~2005572 and
the State of Illinois, and is a joint effort of the University of
Illinois Urbana-Champaign and NCSA.
Any opinions, findings, and conclusions or recommendations expressed
in this material are those of the author and do not necessarily
reflect the views of the National Science Foundation.

\AddToHook{cmd/thebibliography/after}{%
  \setlength{\itemsep}{2pt}%
  \setlength{\parskip}{0pt}%
  \interlinepenalty=10000\relax
}
\bibliographystyle{plain}
\begingroup
\small
\bibliography{WG-Nonlinear-Robin}
\endgroup

\end{document}